\documentclass[11pt]{amsart}
\usepackage[english]{babel}
\usepackage{amssymb, amsmath, mathrsfs, mathtools, amsfonts, amsthm, amscd, yfonts}
\usepackage{latexsym}
\usepackage{indentfirst}
\usepackage{amsxtra}
\usepackage{amssymb}
\usepackage{url}
\usepackage{amsmath}

\usepackage{soul}
\usepackage[normalem]{ulem}

\usepackage{comment}
\usepackage{cancel}
\usepackage{tikz-cd}

\usepackage{xcolor}

\newcommand{\PP}{\mathbb{P}}

\DeclareMathOperator{\Sym}{Sym}

\DeclareMathOperator{\MT}{MT}

\newtheorem{Theorem}{Theorem}
\newtheorem{Proposition}[Theorem]{Proposition}
\newtheorem{Lemma}[Theorem]{Lemma}
\newtheorem{Corollary}[Theorem]{Corollary}

\newtheorem{Question}[Theorem]{Question}
\theoremstyle{definition}
\newtheorem{Definition}[Theorem]{Definition}
\newtheorem{Remark}[Theorem]{Remark}
\newtheorem{Example}[Theorem]{Example}

 \DeclareMathOperator{\Id}{Id}

\newcommand{\Ker}{\operatorname{Ker}}

\DeclareMathOperator{\sgn}{sgn}
\DeclareMathOperator{\rank}{rank}

\newcommand{\Part}{\operatorname{Part}}

\DeclareMathOperator{\GL}{GL}
\DeclareMathOperator{\Tr}{Tr}
\DeclareMathOperator{\seg}{Seg}
\DeclareMathOperator{\tr}{tr}

\DeclareMathOperator{\ptr}{ptr}

\DeclareMathOperator{\PTl}{\overline{PT}}
\DeclareMathOperator{\MTl}{\overline{MT}}

\DeclareMathOperator{\PT}{PT}

\DeclareMathOperator{\Img}{Im}
\newcommand{\angles}[1]{\left\langle#1\right\rangle}
\newcommand{\abs}{\mathrm{abs}}
\newcommand{\cC}{\mathrm C}

\begin{document}
\title[Absolute trace identities and secant varieties]
{Absolute trace identities \\ and secant varieties}

\author[S. Argenti]{S. Argenti}
\address{Department of Mathematics and Statistics, Memorial University of Newfoundland, St. John's, A1C5S7, NL, Canada}
\email{sargenti@mun.ca}

\author[A. Ioppolo]{A. Ioppolo}
\address{Dipartimento di Ingegneria e Scienze dell'Informazione e Matematica, Universit\`a degli Studi dell'Aquila, Via Vetoio 1, 67100, L'Aquila, Italy}
\email{antonio.ioppolo@univaq.it}

\author[S. Marchesi]{S. Marchesi}
\address{Facultat de
  Matem\`atiques i Inform\`atica, Universitat de Barcelona, Gran Via des les
  Corts Catalanes 585, 08007 Barcelona, Spain}
  \address{Centre de Recerca Matem\`atica, Edifici C, Campus Bellaterra, 08193 Bellaterra, Spain}
\email{marchesi@ub.edu}

\author[E. Pascucci]{E. Pascucci}
\address{CMUP, Departamento de Matemática, Faculdade de Ciências, Universidade do Porto, Rua do Campo Alegre 687, 4169-007, Porto, Portugal}
\email{elena.pascucci@fc.up.pt}

\thanks{S. Argenti was supported by the Atlantic Association for Research in the Mathematical Sciences (AARMS) and is part of GNSAGA-INDAM}
\thanks{A. Ioppolo was supported by GNSAGA-INDAM}
\thanks{S. Marchesi was partially supported by PID2024-157142NB-I00 and by the Spanish State Research Agency, through the Severo Ochoa
and María de Maeztu Program for Centers and Units of Excellence in R\&D (CEX2020-001084-M)}
\thanks{E. Pascucci was partially supported by GNSAGA-INDAM and by CMUP, member of LASI, which is financed by national funds through FCT -- Funda\c c\~ao para a Ci\^encia e a Tecnologia, I.P., under the projects with reference UID/00144/2025 and associated DOI given by https://doi.org/10.54499/UID/00144/2025}



\begin{abstract}
We study the absolute trace identities of the algebra $D_k$ of $k\times k$
diagonal matrices over a field of characteristic zero, that is, the trace
identities satisfied by $D_k$ for every choice of scalar trace.
We establish a connection between PI-theory and algebraic geometry:
the coordinate ring of the $(k-1)$-secant variety of any Segre variety
embeds into the relatively free algebra of the absolute trace
identities of $D_k$. As an application, we answer in the affirmative, 
for $k=1,2$, a question of Berele and Catoiu: every absolute trace 
identity of $D_k$ is a consequence of commutativity and a
determinantal identity. Moreover, we also determine the absolute trace codimensions 
of $D_2$ together with their asymptotic behavior and their generating function.
\end{abstract}

\maketitle

\section{\textbf{Introduction}}

The theory of polynomial identities (PI-theory) deals mainly with two problems: the investigation of the algebraic structure of the algebras satisfying a non-trivial polynomial identity (PI-algebras) and the study of the \emph{$T$-ideal} of all the identities satisfied by a given PI-algebra. 
The latter problem is notoriously difficult and an explicit description of the generators of a $T$-ideal is available only in a few significant cases.

A clear illustration of this phenomenon is the case of matrix algebras. 
For $M_2(F)$, an explicit
finite basis for the ordinary polynomial identities is known in each
of the following cases: $F$ is finite \cite{MaltsevKuzmin1978},
$F$ has characteristic zero \cite{Drensky,Razmyslov1973}, or $F$ is
infinite of odd characteristic \cite{Koshlukov2001}. When $F$ is
infinite of characteristic two, even the existence of a finite basis
remains open. Over finite
fields, explicit finite bases are known for $M_3(F)$ \cite{Genov1981}
and $M_4(F)$ \cite{GenovSiderov1982I,GenovSiderov1982II}.
For $n\geq 3$, finding an explicit finite basis for the identities of
$M_n(F)$ remains open over every infinite field $F$.

In sharp contrast with this, over a field $F$ of characteristic zero, the \emph{trace identities} of the full matrix algebra $M_n(F)$, with the “usual trace”, have been completely described in terms of the $n$-th Cayley--Hamilton identity, for every $n\geq 1$ \cite{Procesi1976, Razmyslov1974}.
Furthermore, this polynomial characterizes
matrix algebras in the following precise sense: an
algebra with trace (with $\tr(1)=n$) satisfies the formal Cayley--Hamilton polynomial of degree $n$ if and only if it admits a trace-preserving embedding into $n\times n$ matrices over a commutative algebra. This is the well-known Procesi's embedding theorem \cite{Procesi1987}. Note that the analogous statement is false for ordinary identities \cite{Amitsur1970, Small1971}.

The study of trace identities with the usual trace is not limited to full matrix algebras. In particular, Berele determined the trace identities of the algebra $D_k$ of $k\times k$ diagonal matrices and those of the algebra $UT_k$ of upper triangular matrices \cite{Berele1996}.

More generally, one can consider algebras endowed with an arbitrary \emph{scalar trace}, that is, a linear map $\tr\colon A\to F$ satisfying $\tr(ab)=\tr(ba)$ for all $a,b\in A$ (Definition~\ref{def:scalartrace}). An important motivation for studying such traces in the framework of PI-theory arose from the problem of obtaining a trace analogue of Kemer's characterization of varieties of polynomial growth. In \cite{IoppoloKoshlukovLaMattina2021}, this problem led to the study of $D_2$ endowed with arbitrary scalar traces, rather than restricting to the usual one. Indeed, although its ordinary polynomial identities all follow from commutativity, $D_2$ endowed with a non-zero trace generates varieties of almost polynomial growth, playing a role analogous to that of the Grassmann algebra and $UT_2$ in ordinary PI-theory. In fact, these algebras provided the first examples of an infinite family with this property. 

Other fundamental results of quantitative PI-theory have also found counterparts in the setting of algebras with trace, including Berele's characterization of exponentially bounded trace codimensions \cite{Berele2021} and the existence and integrality of the trace and pure trace exponents for finite-dimensional algebras with scalar trace vanishing on the Jacobson radical \cite{GIL23}.

Since $D_k$ is commutative, every linear map $D_k\to F$ is a trace, that is,
every scalar trace on $D_k$ is a \emph{weighted} one (see
Section~\ref{sec: Dk and absolute}). The trace identities of $D_2$ are known
for every trace \cite{IoppoloKoshlukovLaMattina2021}, and further results on
$D_k$ were obtained in \cite{IKL21b,IKL22} (see also \cite{Berele2025}).
Weighted traces also arise on the algebra $UT_k$ of upper triangular
matrices: Ioppolo and Pascucci gave a complete description of the trace identities of $UT_2$
and proved general structural results in arbitrary size \cite{IoppoloPascucci2025}.

A different point of view on weighted traces on $D_k$ was adopted by Berele and Catoiu \cite{BereleCatoiu}, who established a connection between the trace identities of $D_k$ and the \emph{specialized} power symmetric functions, defined in terms of a $k$-tuple of
non-zero scalars. When these scalars are positive integers, they are just
ordinary power symmetric functions in which some of the variables are
identified. Bellavitis \cite{Bellavitis1857} gave examples of relations among them, namely the \emph{determinantal identities}. Berele and Catoiu observed that the relations among the specialized power symmetric functions are exactly the \emph{one-variable} pure trace identities
of the algebra of $k\times k$ diagonal matrices endowed with an appropriate weighted trace. They also noticed that the determinantal identities are consequences of the trace identity \[
\Delta_{k+1}\coloneqq \sum_{\sigma \in S_{k+1}} \sgn(\sigma) \Tr(x_{\sigma(1)} \; x_{k+2}) \cdots \Tr(x_{\sigma(k+1)} \; x_{2k+2}),
\]
which can be seen as the trace analogue of the \emph{Capelli identity}. 

Moreover, they observed that this identity does not depend on the choice of weights. Therefore, they shifted the focus from identities holding for a \emph{fixed trace} to identities that hold simultaneously for \emph{every choice of weights}, namely for all possible traces. A trace polynomial with this property is called an \emph{absolute trace identity} (Definition \ref{Def: mixed absolute identity}). Berele and Catoiu proved that all relations between the specialized power symmetric functions holding for every choice of the weights are consequences of the determinantal ones, and hence all the one-variable absolute trace identities of $D_k$ are consequences of $\Delta_{k+1}$.

However, unlike the case of the usual trace, the trace identities of
diagonal matrices with weighted trace are not all consequences of the one-variable ones. 
In this perspective, Berele and Catoiu left as open the analogous problem for several variables; more precisely, they asked the following key question (\cite[Question 5] {BereleCatoiu}), which lies at the heart of the present paper: \begin{center}
\emph{
  Are all absolute pure trace identities of $D_k$ consequences of  $\Delta_{k+1}$?}
\end{center}

Beyond their intrinsic interest, the study of absolute trace identities opens the possibility of investigating traces  with values in a more general coefficient
algebra, rather than only scalar valued traces (e.g., see Definition \ref{Def:exotic} and Proposition \ref{prop:abs=generic}).

In this work, we give an affirmative answer to the Berele--Catoiu question for $k=1,2$. To achieve this, we propose a novel strategy which uncovers a strong connection between PI-theory and algebraic geometry. This connection is made explicit in our first main result (Theorem \ref{thm: embedding}), which provides an embedding of the coordinate ring of the $(k-1)$-secant variety  of a suitable Segre variety into the  relatively free algebra of the absolute trace identities of $D_k$. 

Segre varieties are fundamental objects in projective geometry, and the study of their secant varieties has long been a central and particularly rich topic in classical algebraic geometry. Beyond their intrinsic geometric interest, they provide the natural framework for the study of tensor rank and have found numerous modern applications in areas such as complexity theory, algebraic statistics, and quantum information (see \cite{Landsberg2012} and the references therein).

Thanks to this embedding, two seemingly unrelated questions turn out to be closely linked: on the one hand, the description of the $T$-ideal of absolute trace identities of $D_k$, on the other hand, the description of the ideal of the $(k-1)$-secants of the Segre variety.

When $k=1$, the situation is well understood. Indeed, Hà proved in \cite{Ha} that the ideal of a Segre variety is generated by $2 \times 2$ minors of a generic hypermatrix of indeterminates, and Bernardi extended this description to Segre--Veronese varieties in \cite{Bernardi}.

For $k=2$ Garcia, Stillman and Sturmfels \cite{GSS} conjectured that the ideal of the first secant  variety of a Segre variety is generated by the $3\times 3$ minors of its flattenings. In \cite{Raicu2012}, Raicu settled the conjecture for Segre--Veronese varieties. In particular, this is the result that will allow us, once properly related to PI-theory, to answer the Berele--Catoiu question.

For $k\geq 3$ the question becomes considerably harder, and the ideal of the secant variety is known only in a few cases. A well-known instance was posed by Allman in 2007, in connection with phylogenetic ideals and varieties for the general Markov model \cite{AllmanRhodes}. The so-called \textit{salmon conjecture} \cite[Conjecture 3.24]{PachterSturmfels2005} concerns the generators of the ideal of the variety of secant $3$-planes to the Segre product $\PP^3\times\PP^3\times\PP^3$. Its set-theoretic version has been settled \cite{BatesOeding2011, Friedland2013, FriedlandGross2012}, but to the best of our knowledge the ideal-theoretic version is still open. This is the main obstacle to extending our approach to $k \ge 3$.

The connection between the $(k-1)$-secants of the Segre variety and the absolute trace identities of $D_k$ is not limited to a correspondence between the generators of their respective ideals, but extends also to their numerical invariants. More precisely, the Hilbert series of the first secant variety $\sigma_2(Y_n)$, where $Y_n$ is the Segre embedding
of $(\PP^1)^n$, can be obtained as a weighted sum of the
multiplicities in the decomposition of $F[\sigma_2(Y_n)]$
into irreducible $\GL_2(F)^n$-modules \cite{Raicu2012}. We will show that the same multiplicities determine the absolute trace codimension sequence of $D_2$ through a different weighted sum (Proposition \ref{prop: codim_formula}). Thus, we can compute it explicitly and determine its asymptotic behavior.

The paper is organized as follows. In Section~\ref{sec: PI} we recall the basic notions on algebras with trace and their trace identities, and in Section~\ref{sec: free commutative} we introduce the free commutative trace algebra, the natural setting for the study of diagonal matrices. In Section~\ref{sec: Dk and absolute} we define the absolute trace identities of $D_k$, recall the determinantal identity $\Delta_{k+1}$ and state the Berele--Catoiu question, both in its pure and in its mixed form. Section~\ref{sec:geometry} collects the algebraic-geometric background on Segre varieties, their secant varieties and flattenings, together with Raicu's description of the first secant variety of a Segre variety. In Section~\ref{sec: T-ideals and secant ideals} we establish the
correspondence between absolute trace identities and secant ideals: we embed the
coordinate ring of the $(k-1)$-secant variety of a Segre variety into the
relatively free algebra of the absolute pure trace identities of $D_k$
(Theorem~\ref{thm: embedding}), and we describe the whole $T$-ideal of
absolute pure trace identities in terms of the ideals of the
$(k-1)$-secant varieties $\sigma_k(Y_n)$, $n\geq 1$
(Corollary~\ref{cor:whole-Tideal}). In Section~\ref{sec: Berele-Catoiu} we apply this machinery to answer the Berele--Catoiu question affirmatively for $k=1$ and $k=2$
(Theorems~\ref{thm: absolute pure id of F} and~\ref{th:D2_generators}).
Finally, in Section~\ref{sec: codimensions} we compute the absolute trace codimensions of $D_2$, giving an explicit formula, their asymptotic behavior and their generating function, and we derive upper bounds for the pure trace codimensions of certain commutative trace algebras satisfying $\Delta_3$.

\section{\textbf{Algebras with trace}} \label{sec: PI}
Throughout this paper, $F$ is a field of characteristic zero and $F^\times$ denotes $F\setminus\{0\}. $  We shall consider only unital associative $F$-algebras, which we shall simply call \emph{algebras}. The algebras under consideration are endowed with a trace structure, as specified below.
\begin{Definition}\label{def:trace-algebra}
\emph{An algebra with trace} (or simply a \emph{trace algebra}) is an $F$-algebra $A$ endowed with a linear map $\operatorname{tr} \colon A \to A$, satisfying the following conditions, for all $a, b \in A$,

\begin{enumerate}
    \item $\operatorname{tr}(a)b = b\operatorname{tr}(a)$,
    \item $\operatorname{tr}(ab) = \operatorname{tr}(ba)$,
    \item $\operatorname{tr}(\operatorname{tr}(a)b) = \operatorname{tr}(a)\operatorname{tr}(b)$.
\end{enumerate}
\end{Definition}

The first condition says that, for every $a\in A$,  $\tr(a)$ lies in the center of $A$, $Z(A)$.
	Whenever it is necessary to specify the trace, we write $(A,\tr)$.

\begin{Definition}\label{def:scalartrace}
    A \emph{scalar trace} is a linear map $\operatorname{tr} \colon A \to F$ such that, for all $a,b\in A$,
    \[ \tr(ab) = \tr(ba) . \]
\end{Definition}

Note that a scalar trace can be viewed as a trace in the usual sense by identifying $F$ with $F\cdot1\subseteq A$ where $1$ is the unit of $A$.

    \smallskip

    We now consider algebras with trace in the framework of PI-theory. Let
	\( X=\{x_1,x_2,\ldots\} \)
	be a countable set of non-commuting variables, and let
	$F\langle X\rangle$ denote the free unital associative algebra generated by
	$X$.
	Let $\mathcal M$ be the set of all words in the variables of $X$,
	including the empty word $1$.

The \emph{free trace algebra} (also called \emph{free algebra with trace})
	\(
	F\langle X,\Tr\rangle
	\)
	is generated by $F\langle X\rangle$ together with the central commuting variables \(
	\Tr(M),
	\) for
	\(M\in\mathcal M\), 
	subject to the formal relations
	\begin{align*}
		\Tr(MN)&=\Tr(NM),\\
		\Tr(\Tr(M)N)&=\Tr(M)\Tr(N),
	\end{align*} for every $M,N\in\mathcal M$. Equivalently, \[
    F\langle X, \operatorname{Tr} \rangle \cong F\langle X \rangle \otimes F[\operatorname{Tr}(M) \mid M \in \mathcal{M}].
\]

Notice that we shall use the symbol $\Tr$ (with a capital $T$) to denote the \emph{‘‘formal’’ trace} on the free algebra, in order to distinguish it from the traces defined on the other algebras under consideration.

\begin{Remark}
    We remark that, according to our definition, $F\langle X,\Tr\rangle$ contains the element $\Tr(1)$, corresponding to the formal trace of the empty word. In this way the free trace algebra is itself an algebra with trace; indeed it is a free algebra in the category of unital algebras with trace (see \cite[Chapter 3.10]{AGPRmono}). We stress that this convention is not uniform in the literature, where $\Tr(1)$ is often omitted or specialized to a fixed scalar.
\end{Remark}

The elements of the free algebra with trace are called \emph{trace polynomials}, or simply \emph{polynomials}. In this paper, we shall focus on the \emph{pure} version of these elements.  

Recall that a trace polynomial is called \emph{pure} if every variable occurring in it
		appears inside traces.
		We denote by
\(
F\langle X,\Tr\rangle^{\ptr}
\) the \emph{algebra of pure trace polynomials}, which is the commutative subalgebra of \(F\langle X,\Tr\rangle\) generated by the symbols \(\Tr(M)\), where \(M\in\mathcal M\).
In contrast, the polynomials in \(F\langle X,\Tr\rangle\) are referred to as \emph{mixed trace polynomials}.

\smallskip

Let $(A,\tr)$ be a trace algebra. Every substitution \(
	x_i\longmapsto a_i\in A
	\) induces an evaluation of
	$F\langle X,\Tr\rangle$
	in $A$ by replacing the formal trace $\Tr$ with the given trace $\tr$.
	
	\begin{Definition}\label{def:trace-identity}
		
		A polynomial \(
		f(x_1,\ldots,x_n; \Tr)
		\in
		F\langle X,\Tr\rangle
		\)
		is called a \emph{trace identity} of $(A,\tr)$ if
		\(
		f(a_1,\ldots,a_n; \tr)=0,
		\) for every $a_1,\ldots,a_n\in A$.
		
	\end{Definition}

    Whenever the trace is clear from the context, we omit it from the notation.

    \smallskip
	
	The set of trace identities of $A$ is denoted by $\Id^{\tr}(A)$.  It forms a \emph{trace $T$-ideal} (or $T^{\tr}$-ideal) of the free algebra with trace, that is, an ideal closed under the endomorphisms of $F\langle X,\Tr\rangle$ (i.e., under substitutions of variables $x_i \mapsto f_i$, $f_i \in F\langle X,\Tr\rangle$) and stable under the formal trace $\Tr$.
	
	The pure counterpart of the trace identities is \[
	\Id^{\ptr}(A,\tr) = \Id^{\tr}(A,\tr) \cap F\langle X,\Tr\rangle^{\ptr}. \]
    It is a \emph{pure trace $T$-ideal} (or $T^{\ptr}$-ideal), that is, an ideal of $F\langle X,\Tr\rangle^{\ptr}$ closed under all substitutions $x_i \mapsto f_i$, where $f_i \in F\langle X,\Tr\rangle$, and stable under the formal trace $\Tr$.

    If $S$ is a set of trace polynomials, we denote by
	\(
	\angles{S}_{T^{\tr}}
	\) the trace $T$-ideal generated by $S$. In particular, \(
	\angles{S}_{T^{\tr}}
	\) is the intersections of all the $T^{\tr}$-ideals containing $S$. Similarly, if $S$ is a set of pure trace polynomials, we define
	\(
	\angles{S}_{T^{\ptr}}= \angles{S}_{T^{\tr}} \cap F\langle X,\Tr\rangle^{\ptr}.
	\)

    \smallskip

As in the classical setting of PI-theory, trace identities are completely determined by multilinear trace identities. The vector space of multilinear elements of the free algebra with trace in the first $n$ variables is called the \emph{space of multilinear trace polynomials} in $x_1, \dots, x_n$. It is denoted by $\MT_n$ ($\MT$ stands for \textit{mixed trace}) and its elements are linear combinations of expressions of the type
\[
\Tr(1)^\ell
\left(
\prod_{h=1}^{s}
\Tr \left(x_{i_{h,1}}\cdots x_{i_{h,a_h}} \right)
\right)
x_{k_1} \cdots x_{k_c},
\]
where $\ell,s,c\geq 0$, $a_h\geq 1$ for $1\leq h\leq s$,
and all the indices appearing in the expression are
pairwise distinct and together exhaust $\{1,\ldots,n\}$.
As usual, an empty product is understood to be $1$.
Thus, either the traced or the untraced part may be absent,
and the factor $\Tr(1)^\ell$ is optional.
In particular, for $n=0$, the monomials reduce to
$\Tr(1)^\ell$, with $\ell\geq 0$.

In the literature, the multilinear trace space $\MT_n$ is usually defined without the element $\Tr(1)$ and therefore has dimension $(n+1)!$. With our convention, $\Tr(1)$ is included, and the corresponding multilinear space is infinite-dimensional.

For a fixed trace algebra $(A,\tr)$, the \emph{$n$-th trace codimension of $A$} is defined as
\[
    c_n^{\operatorname{tr}}(A) = \dim_F\MT_n(A),\ \text{ where }\ \MT_n(A) =  \frac{\MT_n}{\MT_n \cap \operatorname{Id}^{\operatorname{tr}}(A)}.
\] If $A$ has a scalar trace $\tr$, $c_n^{\operatorname{tr}}(A)$
  is a positive integer bounded above by $(n+1)!$. This is a consequence of the fact that $A$ satisfies the trace identity $\Tr(1)-\tr(1)$ (recall that $\Tr(1)$ is a formal trace in $F\langle X,\Tr\rangle$, while $\tr(1)\in F$).

The vector space of \emph{multilinear pure trace polynomials} in $x_1, \dots, x_n$ is 
\[ 
\PT_n= \MT_n \cap \ F \langle X, \Tr \rangle^{\ptr}.
\]
Accordingly, the \emph{$n$-th pure trace codimension} of $A$ is
\[
    c_n^{\operatorname{ptr}}(A) = \dim_F \PT_n(A),\ \text{ where }\ \PT_n(A)=\frac{\PT_n}{\PT_n \cap \operatorname{Id}^{\operatorname{tr}}(A)}.
\]
If $A$ has a scalar trace $\tr$, $c_n^{\operatorname{ptr}}(A)$ is a nonnegative integer bounded by $n!$.

In what follows, for $n=0$, we set
\[
\MT_0=\PT_0=F[\Tr(1)].
\]

We conclude this section by highlighting that mixed and pure trace identities are strictly related in the case of a \emph{non-degenerate} trace. Recall that a trace $\tr \colon A \rightarrow A$ is called \emph{degenerate} if there exists a non-zero element $a \in A$ such that, for any $b \in A$, one gets
\[
\tr(ab)=0.
\]
If $\tr$ is non-degenerate, then a trace polynomial
$f'(x_1,\ldots,x_n)$ is a trace identity of the algebra
$A$ if and only if the pure trace polynomial
\[
f=\Tr(f'x_{n+1})
\]
is a trace identity of the same algebra.
Moreover, every multilinear pure trace polynomial in the variables $x_1,\ldots,x_{n+1}$ can be written uniquely in this form for a suitable $f'\in\MT_n$. That is, the linear map 
\[
\begin{aligned}
\MT_n(A) &\longrightarrow \PT_{n+1}(A),\\
f' &\longmapsto \Tr(f'x_{n+1})
\end{aligned}
\]
is bijective. As a consequence, we recover the well-known fact that $c_n^{\operatorname{tr}}(A)=c_{n+1}^{\operatorname{ptr}}(A)$. 

As established in \cite{IoppoloPascucci} (see also \cite{Berele1988, Procesi1976}), the correspondence between pure and mixed trace polynomials also extends to the generators of the corresponding trace $T$-ideals.

\section{\textbf{The free commutative trace algebra}}\label{sec: free commutative}
The main objects of study in this paper are diagonal matrix algebras, which are commutative. Accordingly, it seems natural for us to introduce the free commutative trace algebra to facilitate the study of their trace identities.

Let $\mathcal C \subseteq F\langle X,\Tr\rangle$ be the $T^{\tr}$-ideal generated by the commutator $[x_1,x_2]$. The \emph{free commutative trace algebra} is
\[ F[ X,\Tr] := F\langle X,\Tr\rangle/\mathcal C\] 
and it is a free algebra in the category of commutative unital trace algebras.
We use square brackets in the notation $F[X,\Tr]$ to emphasize the commutative nature of this algebra. This notation should not be confused with that of the ordinary free trace algebra.

Clearly, for every pair of (possibly empty) words \(w_1,w_2\), the polynomial \(\Tr(w_1[x_1, x_2]w_2)\) also belongs to \(\mathcal C\). 
In particular, in a monomial, the ordering of the variables inside and outside every trace symbol is irrelevant modulo $\mathcal C$.

Let 
	\[\mathcal M_{\mathcal C}:= \{ x_1^{i_1}x_2^{i_2}\cdots x_n^{i_n} \mid n,i_1,\dots,i_n\geq 0  \}\]
	be the set of all commutative monomials in the variables of $X$, including the empty monomial $1$. Then, $F[ X,\Tr]$ is generated by the polynomial ring $F[X]$ together with the variables $\Tr(M)$, for $M\in \mathcal M_{\mathcal C}$, subject to the formal relation $\Tr(\Tr(M)N)=\Tr(M)\Tr(N)$. We denote by
	\( F[ X,\Tr]^{\ptr} \)
	the \emph{commutative trace subalgebra of pure trace polynomials}, so that \[F[ X,\Tr] \cong F[X]\otimes F[ X,\Tr]^{\ptr}.\]

	Observe that $\mathcal C \cap F\langle X,\Tr\rangle^{\ptr}$ is generated, as a pure trace $T$-ideal, by the polynomial $\Tr([x_1, x_2]x_3)$. Hence
\[ 
F[ X,\Tr]^{\ptr} \cong \frac{F\langle X,\Tr\rangle^{\ptr}}{ \langle\Tr([x_1, x_2]x_3)\rangle_{T^{\ptr}} }. 
\]

If $(A,\tr)$ is a unital commutative trace algebra, then every evaluation $x_i\mapsto a_i\in A$, for $i\geq 1$, induces a well-defined homomorphism of trace algebras $F[ X,\Tr] \to A$. A commutative polynomial $f(x_1,\ldots,x_n,\Tr)\in F[X,\Tr]$ is called a \emph{commutative trace identity} of $(A,\tr)$ if
\[ 
f(a_1,\ldots,a_n,\tr)=0\qquad \text{for every } a_1,\ldots,a_n\in A. 
\]
The \emph{set of commutative trace identities} of $(A,\tr)$ is denoted by $\Id_{\mathcal C}^{\tr}(A,\tr)$ and it forms a $T^{\tr}$-ideal of the free commutative trace algebra.

There are some obvious yet interesting relations between trace identities and commutative trace identities. 
Clearly, we have that
\[ 
\Id_{\mathcal C}^{\tr}(A,\tr) = \Id^{\tr}(A,\tr)/{{\mathcal C}} . 
\]
Moreover, if $\Id_{\mathcal C}^{\tr}(A,\tr) = \langle f_1,\dots,f_n\rangle_T$, then 
\[
\Id^{\tr}(A,\tr) = \langle \bar f_1,\dots,\bar f_n, [x_1, x_2]\rangle_T,
\]
where, for $1\leq i\leq n,$ $\bar f_i$ denotes an arbitrary preimage of $f_i$ under the natural projection $F\langle X,\Tr\rangle \to F[ X,\Tr]$. Similarly, the \emph{pure part of the commutative trace identities} is 
\[
\Id_{\mathcal C}^{\ptr}(A,\tr) = \Id_{\mathcal C}^{\tr}(A,\tr) \cap F[X,\Tr]^{\ptr}
\]
and $\Id_{\mathcal C}^{\ptr}(A,\tr) = \langle f_1,\dots,f_n\rangle_{T^{\ptr}}$ if, and only if, 
\[
\Id^{\ptr}(A,\tr) = \langle \bar f_1,\dots,\bar f_n, \Tr([x_1, x_2]x_3)\rangle_{T^{\ptr}},
\]
where each $\bar f_i$ is an arbitrary pure trace preimage of $f_i$.
    
As we shall see later on, this simplification will be the key to passing to an algebraic-geometric language. For every nonempty subset $S\subseteq\{1,\ldots,n\}$, define
	\[
	p_S\coloneqq \Tr\left(	\prod_{i\in S}x_i \right) \in F[X,\Tr],
	\]
	where the ordering of the product is immaterial modulo
	$\mathcal C$.
	We also set
	\[
	p_{\varnothing}\coloneqq \Tr(1).
	\]

	If $ \pi=\{S_1,\ldots,S_r\}$ is a set partition of $\{1,\ldots,n\}$, define
	
	\[
	p_{\pi}\coloneqq p_{S_1}\cdots p_{S_r}.
	\]
	
	\begin{Example}
		
		For $n=5$ and
		\(
		\pi=
		\{ \{1,5\},\{3,4\},\{2\}\},
		\)
		we have
		\[
		p_{\pi}
		= 
		\Tr(x_1x_5)
		\Tr(x_3x_4)
		\Tr(x_2).
		\]
		
	\end{Example}

  Although the following lemma is straightforward, we state it explicitly for later reference, as it will be used repeatedly throughout the paper and, in particular, to reformulate our main result in geometric terms.

\begin{Lemma}\label{lemma: basis commutative ptn}
For every $n\geq 1$, let
\[
\PTl_n
=
\dfrac{\PT_n}
{\PT_n \cap \; \mathcal C}.
\]
Then $\PTl_n$ has an $F$-basis given by
\[
\left\{
\Tr(1)^\ell p_\pi
\ \middle|\
\pi\in\Part(n),\ \ell\geq 0
\right\},
\]
where $\Part(n)$ denotes the set of set partitions
of $\{1,\ldots,n\}$.

Equivalently, $\PTl_n$ is a free
$F[\Tr(1)]$-module with basis
\[
\{p_\pi\mid\pi\in\Part(n)\}.
\]
In particular, its rank over $F[\Tr(1)]$
is the $n$-th Bell number.
\end{Lemma}

Analogously, we use the corresponding symbol for the mixed counterpart:
\[
\MTl_n
=
\dfrac{\MT_n}
{\MT_n \cap \; \mathcal C}.
\]

Also in this case, we set
\[
\MTl_0=\PTl_0=F[\Tr(1)].
\]

As previously noted in the context of trace polynomials (see Section~\ref{sec: PI}), it can likewise be shown here the following result.

\begin{Proposition}\label{rem: multilinear}
Any $T^{\tr}$-ideal $I$ in $F[X,\Tr]$ is generated by its \emph{multilinear polynomials}, specifically, by the sets $\{ \MTl_n\cap I \}_{n \ge 0}$. Likewise, any $T^{\ptr}$-ideal $I$ in $F[X,\Tr]^{\ptr}$ is generated by the sets $\{ \PTl_n\cap I \}_{n \ge 0}$.    
\end{Proposition}

In order to decompose $\MTl_n$ and $\PTl_n$ in the sum of finite-dimensional spaces, we introduce the \emph{trace degree} by assigning \emph{trace degree} one to every monomial $p_S$. More in general, we define the \emph{trace degree} of a monomial in $F[X, \Tr]$ as the number of traces appearing in it.

We denote by $\deg_X$ the polynomial
degree (one counts the number of variables, both inside or outside traces) and by $\deg_{\Tr}$ the trace degree (one counts the number of traces).
In particular,
\begin{gather*}
\deg_X(\Tr(1))=0,
\qquad
\deg_{\Tr}(\Tr(1))=1,\\
\deg_X(x_i) = 1, \qquad \deg_{\Tr}(x_i)=0, \\
\deg_X(\Tr(x_i)) = 1, \qquad \deg_{\Tr}(\Tr(x_i))=1.
\end{gather*}

Let $\MTl_{n,r}$ (resp., $\PTl_{n,r}$) be the space of multilinear (resp., pure) polynomials of polynomial degree $n$ and trace degree $r$. More formally, 
\[
\PTl_{n,r}
=
\operatorname{span}_F
\left\{
\Tr(1)^{r-|\pi|}p_\pi
\mid
\pi\in\Part(n),\ |\pi|\leq r
\right\}.
\]

\section{\textbf{Diagonal matrices and absolute trace identities}}\label{sec: Dk and absolute}

Let $D_k$ be the commutative algebra of $k\times k$ diagonal matrices over the field $F$. In what follows, $E_{i,j}$ will denote the elementary matrix unit with $1$ in position $(i,j)$, and $0$ elsewhere.
The trace identities of $D_k$ for the usual trace have been characterized by Berele in \cite{Berele1996} (in the same paper also supertraces were considered).

Throughout this section, we consider only scalar traces
on $D_k$. Since $D_k$ is commutative, every $F$-linear
map from $D_k$ to $F$ is a scalar trace
(see also \cite[Remark 5]{IoppoloKoshlukovLaMattina2021}).
Thus, every such trace $\tr$ is uniquely determined
by scalars $\alpha_1,\ldots,\alpha_k\in F$ such that,
for each diagonal matrix
\[
a=\operatorname{diag}(a_{11},\ldots,a_{kk})\in D_k,
\]
one has
\[
\tr(a)=\alpha_1a_{11}+\cdots+\alpha_ka_{kk}.
\]
We shall use the symbol $t_{\alpha_1,\ldots,\alpha_k}$
to denote this trace. Notice that
\[
t_{\alpha_1,\ldots,\alpha_k}(1)
=\alpha_1+\cdots+\alpha_k.
\]

The mixed trace identities of the algebras
$(D_k,t_{\alpha_1,\ldots,\alpha_k})$ were studied by Ioppolo, Koshlukov and La Mattina in \cite{IoppoloKoshlukovLaMattina2021}, who obtained a characterization for $k = 2$ and computed also the corresponding codimensions. They further employed these algebras to characterize varieties of almost polynomial growth of trace codimensions.

In \cite{BereleCatoiu}, Berele and Catoiu adopted a different perspective. Instead of considering a fixed trace on $D_k$, they studied the entire family of traces defined above, for non-zero scalars. Their central idea was to investigate trace identities that hold on $(D_k,\tr)$ for every choice of a non-degenerate trace $\tr$. 
Recall that the trace  $t_{\alpha_1,\dots,\alpha_k}$ on $D_k$ is non-degenerate if and only if $\alpha_i\neq 0$ for every $i=1,\dots,k$ (\cite{IoppoloKoshlukovLaMattina2021}).

Here we report a slightly different definition of absolute trace identity by dropping the requirement of being non-degenerate.
\begin{Definition}\label{Def: mixed absolute identity}
A polynomial	\(
		f\in
		F\langle X,\Tr\rangle
		\) is called a \emph{absolute (mixed) trace identity} of $D_k$ if it is a trace identity
		of $(D_k,t_{\alpha_1, \dots, \alpha_k})$ for every choice of $\alpha_1,\dots, \alpha_k\in F$.  
\end{Definition}
The corresponding absolute trace $T$-ideal is
			\[\Id^{\tr}_{\abs}(D_k) = \bigcap_{\alpha_1,\dots,\alpha_k\in F} \Id^{\tr}(D_k,t_{\alpha_1, \dots,\alpha_k}).\]

It is worth noting that the assumption of \cite{BereleCatoiu} that the scalars are non-zero is not restrictive. 
Thus, our definition agrees with that given there, as shown in the following.

\begin{Lemma}\label{Lemma: non-zero scalar not rescritive}
 \[\bigcap_{\alpha_1,\dots,\alpha_k\in F^{\times}} \Id^{\tr}(D_k,t_{\alpha_1, \dots,\alpha_k}) = \bigcap_{\alpha_1,\dots,\alpha_k\in F} \Id^{\tr}(D_k,t_{\alpha_1, \dots,\alpha_k}).\]  
\end{Lemma}
\begin{proof}
The inclusion from right to left is immediate.

For the opposite inclusion, let $f(x_1, \ldots, x_n;\Tr)$ belong to the
left-hand side and fix an arbitrary evaluation
$a_1,\ldots,a_n\in D_k$ of its variables. Write
\[
a_i=\operatorname{diag}\left(a_{i}^{(1)},\ldots,a_{i}^{(k)}\right),
\qquad 1\leq i\leq n.
\]
For every choice of $\alpha_1,\ldots,\alpha_k\in F$, the monomial $\Tr(x_{i_1} \cdots x_{i_s})$ is evaluated as
\[
t_{\alpha_1,\ldots,\alpha_k}
(a_{i_1}\cdots a_{i_s})
=
\sum_{j=1}^k
\alpha_j a_{i_1}^{(j)}\cdots a_{i_s}^{(j)}.
\]

Thus, for the fixed evaluation, each trace
factor is a linear polynomial in
$\alpha_1,\ldots,\alpha_k$.
The
value of $f$ can be written as
\[
f(a_1,\ldots,a_n; t_{\alpha_1,\ldots,\alpha_k})
=
\sum_{i=1}^k P_i(\alpha_1,\ldots,\alpha_k)E_{ii},
\]
where the $P_i$'s are polynomials in $k$ variables.

Since $f$ is an identity for every
non-degenerate trace on $D_k$, and $\{E_{ii}\}_{i}$ is a basis of $D_k$, we get
\[
P_i(\alpha_1,\ldots,\alpha_k)=0
\]
whenever $\alpha_1,\ldots,\alpha_k\in F^\times$. Since $(F^\times)^k$ is a dense open set in the Zariski topology of $F^k$, we obtain $P_i=0$ for every $1\leq i\leq k$.

Consequently,
\[
f(a_1,\ldots,a_n;t_{\alpha_1,\ldots,\alpha_k})=0
\]
for every
$\alpha_1,\ldots,\alpha_k\in F$,
including the choices for which some
coefficients are zero. This proves the reverse inclusion.
\end{proof}

We remark that from the previous proof we can deduce a stronger result, that is, in the above intersection it is enough to consider the scalars $\alpha_1,\dots,\alpha_k$ in some open Zariski subset of $F^n$. 

\smallskip

An important consequence of the previous lemma is that we can extend the correspondence between the mixed and pure trace identities discussed at the end of Section \ref{sec: PI}  to the context of absolute trace identities. More precisely, a polynomial $f'(x_1,\ldots,x_n)$ is an absolute trace identity of the algebra $D_k$ if and only if the pure trace polynomial
\[
f=\Tr(f'x_{n+1})
\]
is an absolute trace identity of the same algebra. Therefore, in the following we will focus on the absolute pure trace identities. The corresponding absolute pure trace $T$-ideal is
			\[\Id^{\ptr}_{\abs}(D_k) = \bigcap_{\alpha_1,\dots,\alpha_k\in F} \Id^{\ptr}(D_k,t_{\alpha_1, \dots,\alpha_k}).\]

As stated in \cite{BereleCatoiu}, the following is an absolute trace identity of $D_k$:
\begin{equation} \label{eq: absolute identity of Dn}
\Delta_{k+1}\coloneqq \sum_{\sigma \in S_{k+1}} \sgn(\sigma) \Tr(x_{\sigma(1)} \; x_{k+2}) \cdots \Tr(x_{\sigma(k+1)} \; x_{2k+2}).
\end{equation}

This is clear from the fact that \(\Delta_{k+1}\) is a multilinear polynomial alternating in $k+1$ variables. Nevertheless, we provide an alternative proof, whose underlying idea will play a key role later on in the paper.

\begin{Lemma}\label{lemma: determinal identity}
The polynomial \(\Delta_{k+1}\) is an absolute trace identity of \(D_k\). 
\end{Lemma}
\begin{proof}

First of all we note that the polynomial in (\ref{eq: absolute identity of Dn}) can be rewritten as 
\[
\Delta_{k+1} = \det(M),
\]
where 
\[
M\coloneqq (\Tr(x_ix_{j+k+1}))_{1\leq i,j\leq k+1}.
\]
   
   Now, fix some $\alpha_1, \dots, \alpha_k \in F^\times$. Take the following evaluation of the $x_i$'s in $(D_k, t_{\alpha_1, \dots, \alpha_k})$:
		\[
		\bar x_i= a_i^{(1)}E_{11}+ \cdots + a_i^{(k)}E_{kk},
		\qquad
        \bar x_{i+k+1}= b_i^{(1)}E_{11}+ \cdots + b_i^{(k)} E_{kk},
		\]
        for $1\leq i \leq k+1$. Then, due to the orthogonality of the simple components,  
        \[
		\Tr(\bar x_i\bar x_{j+k+1})
		= \alpha_1 a_i^{(1)} b_j^{(1)} + \cdots + \alpha_k a_i^{(k)} b_j^{(k)}
		\] 
        for $1 \leq i,j\leq k+1$. Hence, the evaluation of $M$ is
			\[ \overline{M} =
\sum_{i=1}^{k} \alpha_i
\begin{pmatrix}
a_1^{(i)}\\
\vdots\\
a_{k+1}^{(i)}
\end{pmatrix}
\begin{pmatrix}
b_1^{(i)}&
\cdots&
b_{k+1}^{(i)}
\end{pmatrix}.
		\] Thus
		$\overline{ M}$
		is the sum of $k$ matrices, each of rank at most one, and therefore
		\(
		\rank(\overline{ M})\le k.
		\)
		Consequently, being the rank of $\overline{ M}$ strictly less than $k+1$, its determinant
		\(
		\det(\overline{ M})=0. 
		\)
     In particular, the determinant of $M$ is zero
		for every evaluation and every choice of
		$\alpha_1, \dots, \alpha_k\in F^\times$.
This shows that $\Delta_{k+1}$ is an absolute trace identity for $D_k$.
\end{proof}

In (\cite[Question 5]{BereleCatoiu}), Berele and Catoiu asked the following.

\begin{Question}\label{Question}
Are all absolute pure trace identities of $D_k$ consequences of $\Delta_{k+1}$ and commutativity?    
\end{Question}

We now consider the mixed counterpart of Question~\ref{Question}.
Applying the correspondence between pure and mixed polynomials to the Berele--Catoiu determinantal identity, we get
\[
\Delta_{k+1}
=
\Tr(\Delta_{k+1}'x_{2k+2}),
\]
where
\[
\Delta_{k+1}'
:=
\sum_{\sigma\in S_{k+1}}
\sgn(\sigma)
\Tr(x_{\sigma(1)}x_{k+2})
\cdots
\Tr(x_{\sigma(k)}x_{2k+1})
x_{\sigma(k+1)}.
\]

Hence, Question~\ref{Question}
is equivalent to the following one.

\begin{Question}\label{Question mixed}
Are all absolute mixed trace identities of $D_k$
consequences of $\Delta_{k+1}'$ and commutativity?
\end{Question}
 
Our main goal is to address the questions above. Since $D_k$ is commutative, we shall work within the framework of free commutative trace algebras developed in Section~\ref{sec: free commutative}. The main novelty of our approach is to reformulate these problems in algebraic-geometric terms. To this end, in the next section we recall some fundamental notions concerning Segre varieties and their secant varieties.

\smallskip

We conclude this section with an observation from \cite{BereleCatoiu} that highlights a key advantage of studying absolute trace identities: they provide a natural framework for considering traces with values in a more general coefficient algebra.
Let $A$ be an $F$-algebra, and let $K$ be either a field extension
of $F$ or, more generally, a commutative $F$-algebra. The algebra $A$ may be equipped with a trace function taking values in $K$ rather than in $F$.

\begin{Definition}
    Let $A$ and $K$ be unital algebras over $F$ with $K$ commutative. An \emph{exotic trace} is a linear map $\tr \colon A\to K$ such that 
    \[ \tr(ab) = \tr (ba),\qquad\forall a,b\in A. \]
\end{Definition}

In this setting, one can still study trace identities of $A$ with coefficients in $F$. It is clear how to define pure trace identities. More in general, one needs to evaluate the polynomials in $A\otimes K$.

\begin{Definition}\label{Def:exotic}
    Let $\tr \colon A\to K$ be an exotic trace. A trace polynomial identity is an element of $F \langle X,\Tr \rangle$ vanishing for every evaluation ${F \langle X,\Tr \rangle} \to A\otimes_F K$.
    We denote the set of this kind of identities as $\Id^{\tr}_F(A,\tr)$.
\end{Definition}

Note that if $K$ is a field extension of $F$, then 
\[\Id^{\tr}_F(A,\tr) = \Id^{\tr}_K(A\otimes K,\tr)\cap F \langle X,\Tr \rangle.\]

It is easy to observe that, analogously to the classical setting of traces, every exotic trace on $D_k$ is of the form $t_{\alpha_1,\dots,\alpha_k}$, with $\alpha_i\in K$.

The case of absolute trace identities of $D_k$ corresponds to “promoting" the coefficients $\alpha_1,\ldots,\alpha_k$ to free generators of the polynomial algebra $K=F[\alpha_1,\ldots,\alpha_k]$. Then, we define the \emph{generic trace} of $D_k$ as the resulting exotic trace ${t}_{\alpha_1,\ldots,\alpha_k} \colon D_k \to F[\alpha_1,\ldots,\alpha_k]$.

\begin{Proposition}\label{prop:abs=generic}
    For any trace polynomial $f\in F \langle X,\Tr \rangle$, the following are equivalent:
    \begin{enumerate}
        \item $f$ is an absolute trace identity of $D_k$,
        \item $f$ is a trace identity of $D_k$ with the generic trace,
        \item $f$ is a trace identity of $D_k$ with any exotic trace.
    \end{enumerate}
\end{Proposition}
\begin{proof}
    To see that (1) implies (2), assume that $f\in F[X,\Tr]$ is an absolute trace identity of $D_k$ and fix an evaluation $v \colon F[X,\Tr]\to D_k \otimes F[\alpha_1,\ldots,\alpha_k]$. Then, 
    \[ v(f) = \sum_{i=1}^k P_i(\alpha_1,\dots,\alpha_k)E_{ii} \]
    for some polynomials $P_i\in F[\alpha_1,\ldots,\alpha_k]$. Any choice $\overline\alpha_1,\ldots,\overline\alpha_k\in F$ induces an algebra homomorphism $\pi \colon F[\alpha_1,\ldots,\alpha_k]\to F$, such that $\pi(\alpha_i)=\overline\alpha_i$. Thus $(id \otimes \pi)\circ v \colon F[X,\Tr] \to D_k $ is an evaluation in $D_k$. Since $f$ is an absolute trace identity, we get $(id \otimes \pi)( v(f))=0$, that is, 
    \[ 
    \pi(P_i)=P_i(\overline\alpha_1,\ldots,\overline\alpha_k)=0.
    \]
    Since $\pi$ is arbitrary, we get $P_i=0$, that is $f$ is a polynomial trace identity of $D_k$ with the generic trace.

    To see that (2) implies (3), assume that $f\in F[X,\Tr]$ is a polynomial trace identity of $D_k$ with the generic trace, and consider an exotic trace $t_{\overline\alpha_1,\ldots,\overline\alpha_k} \colon D_k\to K$ for some $\overline\alpha_1,\ldots,\overline\alpha_k \in K$. Then, there exists a unique algebra homomorphism $\bar v  \colon F[\alpha_1,\ldots,\alpha_k]\to K$ such that the following diagram commutes
    \[  
    \begin{tikzcd}
        D_k \arrow[r] \arrow[rd] & F[\alpha_1,\ldots,\alpha_k] \arrow[d,"\bar v"] \\
         & K 
    \end{tikzcd}
    \]
    Hence, every evaluation $F[X,\Tr]\to D_k \otimes K$ can be factored as
    \[  
    \begin{tikzcd}
        F[X,\Tr] \arrow[r] \arrow[rd] & D_k \otimes F[\alpha_1,\ldots,\alpha_k] \arrow[d,"id\otimes \bar v"] \\
         &  D_k \otimes K
    \end{tikzcd}
    \]
    As $f$ is a polynomial identity of $D_k$ with the generic trace, then it must be an identity for $t_{\overline\alpha_1,\ldots,\overline\alpha_k}$. 

    Finally, (3) implies (1) since the scalar trace are the exotic traces with $K=F$.
\end{proof}

We shall use this approach later when we introduce the method of generic elements. As we shall see, this method can also be used to reformulate the proof of Lemma \ref{lemma: determinal identity}.

\section{\textbf{Secant varieties of Segre varieties}}\label{sec:geometry}

The connection established in this paper between algebraic geometry and PI-theory is, to the best of our knowledge, new. For the reader's convenience, we therefore recall the algebraic geometric setting and some standard facts that will be used throughout the paper. Specifically, we will browse over Segre varieties and its secant varieties, passing through the flattening techniques which allow an explicit description of their defining ideals.

\subsection{Secant varieties}\label{subsec: secant} Consider a projective variety $Y$ in $\PP^N = \PP(W)$, where $W$ is a $(N+1)$-dimensional vector space over $F$. Denote by $\sigma_k(Y) \subset \PP^N$ its $(k-1)$-\textit{secant variety}, i.e., the Zariski closure of the union of all $(k-1)$-dimensional linear spaces spanned by $k$ different points on $Y$ in generic position. \\
Given the affine cone $\hat{Y}$ over $Y$, we can describe the affine cone over the secant variety as the closure of the image of:
$$
\begin{array}{rccc}
s_k \colon & \hat{Y}\times \cdots \times \hat{Y} & \longrightarrow & W\\
& (\eta_1, \ldots, \eta_k) & \mapsto &  \sum_{i=1}^k \eta_i.
\end{array}
$$
In turn, the previous application induces the following ring map:
$$
s_k^\# \colon \Sym (W^*) \longrightarrow F[\hat{Y}\times \cdots \times \hat{Y}] \cong F[\hat{Y}] \otimes_F \cdots \otimes_FF[\hat{Y}],
$$
where $\Sym(W^*)$ denotes the symmetric algebra of $W^*$ and $F[\hat{Y}]$ denotes, as usual, the coordinate ring of the variety. \\

It is known that the ideal $I(\widehat{\sigma_k(Y)})$ and the coordinate ring $F[\widehat{\sigma_k(Y)}]$ of the affine cone over the secant variety are, respectively, the kernel and image of $s_k^\#$ (see, for example, \cite[Section 2A]{Raicu2012}). Since the affine cone $\widehat{\sigma_k(Y)}$ is invariant under scaling, its ideal is homogeneous and consists exactly of polynomials whose homogeneous components vanish on $\sigma_k(Y)$; that is, it coincides with the homogeneous ideal of
$\sigma_k(Y)$, and $F[\widehat{\sigma_k(Y)}]$ is the homogeneous coordinate
ring of $\sigma_k(Y)$. To simplify the notation, we drop the hat from now on and
write $I(\sigma_k(Y))$ and $F[\sigma_k(Y)]$ in both the affine and the
projective setting.

Since our main interest lies in the ideal and coordinate rings of the secant variety, let us briefly expand on the previous paragraph. Taking $f \in \Sym(W^*)$ and considering it as a regular function on $W$, we have that $s_k^\#(f) = f\circ s_k$, hence
$$
s_k^\#(f)(\eta_1,\ldots,\eta_k) = f(s_k(\eta_1,\ldots,\eta_k)) = f \left(\sum_{i=1}^k \eta_i \right).
$$
Therefore
$$
\ker s_k^\# = \left\{f \in \Sym (W^*) \:|\: f \left(\sum_{i=1}^k \eta_i \right)= 0 \:\mbox{ for each} \: \eta_i \in \hat{Y}\right\}
$$
which implies that $\ker s_k^\# \subset I(\sigma_k(Y))$. The reciprocal inclusion follows directly from definition.

Once known the description of the ideal, the one of the coordinate ring is a direct consequence.\\

\subsection{Segre varieties}
Consider a family of $(m_i+1)$-dimensional vector spaces $U_i$, for $i=1,\ldots,n$, each with a basis $e_{i,0},\ldots,e_{i,m_i}$. Denote $\overline{m}=(m_1,\dots,m_n)$ and set $T_{\overline{m}}= U_1\otimes \cdots \otimes U_n$, whose basis is given by $e_{i_1,\ldots,i_n}= e_{1,i_1}\otimes \cdots \otimes e_{n,i_n}$. Its dual basis in $T_{\overline{m}}^*$ will be denoted by $z_{i_1,\ldots,i_n}$.

The Segre variety $Y_{\overline{m}}$, of dimension $M = \sum_{i=1}^n m_i$, is defined as the image of the following map
$$
\begin{array}{rcl}
\seg \colon \PP(U_1)\times \cdots \times \PP(U_n) & \longrightarrow & \PP(U_1 \otimes \cdots \otimes U_n)\\
([u_1],\ldots,[u_n]) & \mapsto & ([u_1\otimes \cdots \otimes u_n]).
\end{array}
$$

It is well known that the previous map defines an embedding. 
Denoting, as before, the affine cone of the Segre variety
by $\hat{Y}_{\overline{m}}$, we have that the points of
$\hat{Y}_{\overline{m}}$ are exactly the tensors of rank
at most one in $U_1\otimes\cdots\otimes U_n$.
Analogously, the affine cone over its $(k-1)$-secant variety is the Zariski closure of the set of tensors of rank at most $k$. 

A nice description of the ideal defining the secant varieties of Segre varieties, which in fact represents the novel connection with PI-theory introduced in this work, passes through the existence of a dominant map from an affine space to the Segre variety.

\begin{Lemma}\label{lemma-dominant}
    Consider $Y_{\overline{m}} = \seg\left( \PP(U_1) \times \cdots \times \PP(U_{n})\right)$. 
    The map
    $$
    c_{\overline{m}} \colon  \mathbb{A}^{M+1}   \longrightarrow \hat{Y}_{\overline{m}} \\
    $$
    that sends
    $$ (\lambda,t_{1,1}, \ldots, t_{1,m_1}, \ldots, t_{n,1}, \ldots, t_{n,m_{n}}) 
   $$
   to
   $$\lambda \bigotimes_{i=1}^{n} \left(e_{i,0}+\sum_{j=1}^{m_{i}} t_{i,j} e_{i,j}\right)
    $$
    is dominant. Equivalently, the induced morphism of coordinate rings
    $$
    c_{\overline{m}}^\# \colon F[\hat{Y}_{\overline{m}} ] \longrightarrow F[\mathbb{A}^{M+1}]
    $$
    is injective.
\end{Lemma}
\begin{proof}
    Consider all rank 1 tensors of type
    $$
    (a_1 e_{1,0} + \sum_{j=1}^{m_1} b_{1,j} e_{1,j})\otimes \cdots \otimes (a_n e_{n,0} + \sum_{j=1}^{m_n} b_{n,j} e_{n,j}) \:\:\mbox{ with } \:\: \prod_{i=1}^n a_i \neq 0,
    $$
    which describes the open dense subset of $\widehat{Y}_{\overline{m}}$ that can be defined as $\widehat{Y}_{\overline{m}} \cap V  \subset U_1 \otimes \cdots \otimes U_n$, being $V$ defined by the non vanishing of the first coordinate of the ambient space. Every tensor of this form can be rewritten as
    $$
    \prod_{i=1}^n a_i\left( \bigotimes_{i=1}^n (e_{i,0} + \sum_{j=1}^{m_i} \left( \frac{b_{i,j}}{a_i} e_{i,
    j})\right) \right)
    $$
    which clearly belongs to the image of $c_{\overline{m}}$. The statement follows.
\end{proof}

To fix notations, we make the following identifications
\begin{equation*}
\begin{split}
F[\mathbb A^{M+1}]
&\equiv F[\alpha,u_{1,1},\ldots,u_{1,m_1},
\ldots,u_{n,1},\ldots,u_{n,m_n}],\\
F[\mathbb A^{M+1}]^{\otimes k}
&\equiv F[\alpha_j,u_{1,1}^{(j)},\ldots,u_{1,m_1}^{(j)},
\ldots,u_{n,1}^{(j)},\ldots,u_{n,m_n}^{(j)}
\mid j=1,\dots,k].
\end{split}
\end{equation*}
where $\alpha$ and $u_{i,s}$ denote, respectively, the dual coordinates of $\lambda$ and $t_{i,s}$, which described the affine space in the previous lemma. We also set $u_{i,0}^{(j)}=1$ for all $i=1,\dots,n$
and $j=1,\dots,k$.

\begin{Proposition}\label{prop:bridge}
Let
\[
 \varphi_{\overline m,k}:=(c_{\overline m}^k)^\#\circ s_k^{\#} \colon F[T_{\overline m}]\longrightarrow F[\mathbb A^{M+1}]^{\otimes k}.
\]
Then, for every $\overline m=(m_1,\dots,m_n)$, $k\geq1$, we have 
\[ 
\varphi_{\overline m,k}(z_{i_1,\dots,i_n}) = \sum_{j=1}^k \alpha_j u_{1,i_1}^{(j)}\cdots u_{n,i_n}^{(j)}. 
\]
Moreover,
\begin{equation}\label{eq:bridge-kernel}
 \ker\varphi_{\overline m,k}=I(\sigma_k(Y_{\overline m})).
\end{equation}
\end{Proposition}

\begin{proof}
    By definition of the dual map 
    \[ \varphi_{\overline m,k}(z_{i_1,\dots,i_n}) = (s_k\circ c_{\overline m}^k)^\#(z_{i_1,\dots,i_n}) = z_{i_1,\dots,i_n} \circ s_k\circ c_{\overline m}^k. \]
    Hence, $\varphi_{\overline m,k}(z_{i_1,\dots,i_n})$ is the map that, for every $(\lambda^{(j)},t^{(j)}_{i,s})$, gives the coefficients of $s_k (c_{\overline m}^k(\lambda^{(j)},t^{(j)}_{i,s}))$ in terms of the basis $e_{i_1,\dots,i_n}\in T_{\overline{m}}$.
    The first claim now follows since     
\[
s_k \left( c_{\overline m}^k \left(\lambda^{(j)},t^{(j)}_{i,s} \right) \right) = \sum_{j=1}^k \lambda^{(j)} \bigotimes_{i=1}^{n} \left(e_{i,0}+\sum_{s=1}^{m_{i}} t_{i,s}^{(j)} e_{i,s}\right). \\   
\]

    Since $c_{\overline m}$ is dominant, and the product of dominant maps is again dominant,
    $(c_{\overline m}^k)^\#=(c_{\overline m}^\#)^{\otimes k}$ is injective. Therefore, by definition of $\varphi_{\overline m,k}$,
    \[
    \ker\varphi_{\overline m,k}=\ker s_k^{\#}.
    \]
    The latter kernel is $I(\sigma_k(Y_{\overline m}))$ as stated in Subsection \ref{subsec: secant}.
\end{proof}

\subsection{Flattenings} 
The study of Segre varieties and their secant varieties is a classical and long-standing problem in algebraic geometry, which has been approached from a variety of perspectives, ranging from classical geometric methods to tensor descriptions and representation theory. At the same time, the subject remains remarkably relevant to contemporary mathematics and its applications, through its connections with tensor decomposition and rank problems arising in biology, statistics, computational complexity, and, more recently, polynomial neural networks. 
For a deeper description of the content presented in this section, we refer the interested reader to \cite{Landsberg2012}.

\medskip

An interesting way to find generators of the ideal $I({\sigma_k(Y_{\overline{m}})})$ of the $(k-1)$-secant variety of a Segre variety $Y_{\overline{m}} = \seg \left( \PP(U_1)\times \cdots \times \PP(U_n) \right)$ is given by \textit{flattening} the tensors describing it. 

\begin{Remark}
    The description we present extends more generally to Segre--Veronese varieties. For the purposes of this work, however, we restrict our discussion to Segre varieties. 
\end{Remark}

Consider a disjoint decomposition 
$$
\{1,\ldots,n\} = I \sqcup J
$$
and divide the vector spaces, which define the Segre variety, accordingly. This means that we can now see the elements in 
$$
T_{\overline{m}} = T_I \otimes T_J = \left(\bigotimes_{i\in I} U_i \right) \otimes \left(\bigotimes_{j\in J} U_j \right)
$$
as 2-tensors, i.e., a matrix, in $T_I \otimes T_J$. This perspective is called an \textit{$(I,J)$-flattening} of our tensor.

The inclusion
$$
\seg(\PP(U_1) \times \cdots \times \PP(U_n)) \hookrightarrow \seg_{I,J}(\PP(T_I) \times \PP(T_J)),
$$
where 
$$
\seg_{I,J}: \PP(T_I) \times \PP(T_J) \hookrightarrow \PP(T_I \otimes T_J)
$$
denotes the 2-factor Segre embedding, induces the following one on the secant varieties
$$
\sigma_k(\seg(\PP(U_1) \times \cdots \times \PP(U_n))) \hookrightarrow \sigma_k(\seg_{I,J}(\PP(T_I) \times \PP(T_J))).
$$
It is known (see for example \cite{Landsberg2012}) that the latter secant varieties coincide with the projectivization of the set of matrices in $T_I \otimes T_J$ of rank at most $k$. In turn, this set is defined by the $(k+1)$-minors of the generic matrix in $T_I \otimes T_J$ of rank at most $k$. The previous construction allows us to state the following result.
\begin{Lemma}
    For any decomposition $I \sqcup J$ and any $k\geq 1$, the ideal of $(k+1)$-minors of the generic matrix given by the $(I,J)$-flattening of $U_1 \otimes \cdots \otimes U_n$ is contained in the ideal of
    $$
    \sigma_k(\seg(\PP(U_1) \times \cdots \times \PP(U_n))).
    $$
\end{Lemma}
It is natural to ask ourselves if the homogeneous parts of the equations obtained by such minors are enough to define the ideal $I({\sigma_k(Y_{\overline{m}})})$ of the $(k-1)$-st secant variety.
For Segre--Veronese varieties and $k=1$ (which corresponds to the variety itself), this was proved by Bernardi in \cite{Bernardi}. For $k=2$, Raicu gave the answer in \cite{Raicu2012}. Once again, even if Raicu's result holds in the much wider setting of Segre--Veronese variety, we will state it only for Segre varieties. Let us introduce some notation in order to properly state the theorem.\\
Denote by $\mu = (\mu_1,\ldots, \mu_t) \vdash r$ a partition of a non-negative integer $r$. Given $U$ a vector space, we denote by $S_\mu U$ the corresponding irreducible representation of $\GL(U)$. Consider $\lambda = (\lambda^1,\cdots,\lambda^n)$ a set of partitions of $r$, i.e., $\lambda^i \vdash r$ for each $i=1,\ldots,n$, and denote by $S_{\lambda^1}U_1 \otimes \cdots \otimes S_{\lambda^n}U_n$ the corresponding irreducible representation of $\GL(U_1)\times \cdots \times \GL(U_n)$.

Set
$$
f_\lambda = \max_{i=1,\ldots,n}\{\lambda_2^i\} \mbox{ and } e_\lambda = \sum_{i=1}^n \lambda_2^i. 
$$ 
We now define the integer $\nu_{\lambda,r}$ according to the following rules: 
\begin{itemize}
\item[-] if some of the partitions $\lambda^i$ has more than two parts, or if $e_{\lambda} < 2 f_\lambda$, then $\nu_{\lambda,r} = 0$;
\item[-] if $e_\lambda \geq r-1$, then 
\begin{equation}\label{eq: mult1}
\nu_{\lambda,r} = 
\left\{
\begin{array}{ll}     
 \frac{r}{2}  - f_\lambda & \mbox{ if } e_\lambda \mbox{ is odd and } r \mbox{ is even},\vspace{2mm}\\
\lfloor \frac{r}{2} \rfloor - f_\lambda +1 & \mbox{ otherwise};
\end{array}
\right. 
\end{equation}
\item[-] if $e_\lambda < r-1$ and $e_\lambda \geq 2f_\lambda$, then 
\begin{equation}\label{eq: mult2}
\nu_{\lambda,r} = 
\left\{
\begin{array}{ll}     
 \frac{e_{\lambda}+1}{2} - f_\lambda & \mbox{ if } e_\lambda \mbox{ is odd},\vspace{2mm}\\
\frac{e_{\lambda}}{2} - f_\lambda +1 & \mbox{ otherwise}.
\end{array}
\right. 
\end{equation}
\end{itemize}

We are now ready to state Raicu's result. Notice that the Segre variety will be constructed using dual vector spaces, to ensure an easier expression of the group action.

\begin{Theorem}[{\cite[Theorem 4.1]{Raicu2012}}]\label{thm: Raicu}
Let $Y_{\overline{m}}=\seg(\PP(U_1^*)\times \cdots \times\PP(U_n^*))$ be the Segre variety defined by the vector spaces dual to $U_i$. The ideal of $\sigma_2(Y_{\overline{m}})$ is generated by the $3 \times 3$ minors of flattenings and, moreover, for every non-negative integer $r$, we have the following decomposition of the $r$ part of its homogeneous coordinate ring
$$
F[\sigma_2(Y_{\overline{m}})]_r = \bigoplus_{\substack{\lambda=(\lambda^1,\cdots,\lambda^n), \\ \lambda^i \vdash r}} (S_{\lambda^1}U_1 \otimes \cdots \otimes S_{\lambda^n}U_n )^{\nu_{\lambda,r}},
$$
with $\nu_{\lambda,r}$ previously defined.
\end{Theorem}

\section{\textbf{$T$-ideals and secant ideals}}\label{sec: T-ideals and secant ideals}

In this section, we establish a connection between the absolute trace identities of diagonal matrices and the ideal defining secant varieties of Segre varieties. More precisely, in Theorem \ref{thm: embedding} we shall obtain the following embedding
\begin{equation}\label{eq: embedding}
\begin{array}{rcl}
F\bigl[\sigma_k(Y_{\overline m})\bigr]
&\hookrightarrow&
\displaystyle\frac{F\langle X,\operatorname{Tr}\rangle^{\mathrm{ptr}}}
{\operatorname{Id}_{\mathrm{abs}}^{\mathrm{ptr}}(D_k)}.
\end{array}
\end{equation}

To this end, we start by describing the multilinear absolute trace identities of $D_k$ using the \emph{method of generic elements}, which is well-known in the ordinary PI-theory. The underlying idea is to evaluate, for each $i\geq 1$, the variable $x_i$ in the generic element 
\[
\sum_{j=1}^k u_i^{(j)}E_{jj},
\]
where  the $u_i^{(j)}$'s are commuting indeterminates.

Let $\alpha_1, \ldots, \alpha_k$ be commuting indeterminates and consider the polynomial algebras
\begin{equation*}
\begin{split}
B_{k,n} & \coloneqq  F[\alpha_1,\dots,\alpha_k,u_1^{(1)},\ldots,u_n^{(1)},\dots,u_1^{(k)},\ldots,u_n^{(k)}], \\  
B_k  & \coloneqq \bigcup_{n=1}^\infty B_{k,n}.  
\end{split}
\end{equation*}

Given the algebra \(D_k\), consider the tensor product
\[
B_k\otimes D_k
\]
endowed with the trace \(1\otimes t_{\alpha_1,\dots,\alpha_k}\).

\begin{Definition}
The \emph{generic evaluation map} \[
		\chi_{k} \colon F[X,\Tr]	\longrightarrow	B_k\otimes D_k
		\]
		is the trace homomorphism determined by \begin{equation*}
			\chi_{k}(x_i) = \sum_{j=1}^k u_i^{(j)}E_{jj},\qquad i\geq 1.
		\end{equation*}
		We denote by the same name (and symbol) the map
		\[ \chi_{k} \colon F[X,\Tr]^{\ptr}	\longrightarrow	B_k \]
		obtained by restriction to the pure trace polynomials.
	\end{Definition}

The action of $\chi_k$ on a pure trace monomial is given by 
\[ \chi_k(\Tr(x_{i_1}\cdots x_{i_n})) = t_{\alpha_1,\dots, \alpha_k} \left(\sum_{j=1}^k u_{i_1}^{(j)}\cdots u_{i_n}^{(j)}E_{jj}\right)
    = \sum_{j=1}^k \alpha_j u_{i_1}^{(j)}\cdots u_{i_n}^{(j)}.
\]

\smallskip 

Studying the kernel of the map $\chi_{k}$ provides information on the absolute trace identities of $D_k$, as stated below.

\begin{Lemma}\label{lem:kernel-En}
    Modulo the T-ideal $\mathcal C$, the absolute trace identities of $D_k$ coincide precisely with the kernel of $\chi_{k}$, namely 
        \[ \operatorname{Id}^{\mathrm{tr}}_{\mathrm{abs},\mathcal C}(D_k) = \ker \chi_{k}.
\]
Here $\operatorname{Id}^{\mathrm{tr}}_{\mathrm{abs},\mathcal C}(D_k)$ denotes 
the image of the absolute trace ideal in the free commutative trace algebra.
\end{Lemma}

\begin{proof}
        Let $v \colon F[X,\Tr]\to D_k$ be an evaluation map. It is clear that there exists a unique homomorphism of trace algebras $\tilde{v} \colon B_k\otimes D_k \to D_k$ such that the following diagram commutes
    \[ \begin{tikzcd}
        F[X,\Tr] \arrow[r,"\chi_k"] \arrow[dr,"v"] & (B_k\otimes D_k, 1 \otimes t_{\alpha_1,\dots,\alpha_k}) \arrow[d,"\tilde{v}"] \\
         & (D_k, t_{\alpha_1,\dots,\alpha_k})
    \end{tikzcd}. \]
    Indeed, if $v(x_i) = \sum_{j=1}^k a_i^j E_{jj} $, with $a_i^j\in F$, it is enough to set $\tilde{v}(u_i^{(j)})=a_i^{j}$.

    Therefore, if $f\in \Ker \chi_k$, then $f\in \Ker v$ for any evaluation $v$, i.e., $f$ is an absolute trace identity.

    Conversely, if $f\in \operatorname{Id}^{\mathrm{tr}}_{\mathrm{abs},\mathcal{C}}(D_k)$ we have $\chi_k(f)=\sum_{j=1}^k P_j(\alpha,u)E_{jj}$, where $P_j(\alpha,u)$ is a polynomial in $B_k$ for every $j=1,\dots,k$. Since $\tilde{v}(\chi_k(f)) = v(f) = 0$, $P_j(\alpha,u)$ vanishes for any scalar specialization $ \tilde{v} \colon B_k\to F $ . Thus, $P_j(\alpha,u)=0$ for all $j=1,\dots,k$, which implies that $f\in\Ker \chi_k$.
    \end{proof}

Consider the Segre variety $Y_{\overline m}=\seg( \PP(U^*_1)\times \cdots \times \PP(U^*_n)) \subseteq \PP(T_{\overline m}^*)$ defined by the vector spaces dual to $U_i$. In this setting, maintaining the notation of Section \ref{sec:geometry}, the coordinate ring $F[T_{\overline m}^*]$ is generated by the elements $e_{i_1\ldots i_n}\in T_{\overline m}$.

The desired embedding depends on a choice of $n$ disjoint sets of variables $\{x_{i,1},\dots,x_{i,m_i}\}\subseteq X$ of cardinality $m_1,\dots,m_n$. To simplify the computations we fix once and for all a canonical choice as follows. Given $\overline{m}=(m_1,\dots,m_n)$, set $m'_1=0$ and $m'_i=m_1+\dots +m_{i-1}$ for $i=2,\dots n$. Then, we set
\[ x_{i,j} = x_{m'_i+j}, \qquad \text{for all }\ i=1,\dots,n ,\ j=1,\dots,m_i. \]

We also set $x_{i,0}=1$ for any $i=1,\dots,n$. We define the following injective algebra homomorphism 
\[ \begin{array}{rccc}
   \iota_{\overline m} \colon &  F[T_{\overline m}^*] & \longrightarrow & F[X,\Tr]^{\ptr} \\
     & e_{i_1, \ldots,i_n} & \longmapsto & \Tr(x_{1,i_1} \cdots x_{n,i_n}).
    \end{array}
\]

\begin{Example}
    For example, choosing $\overline m=(2,3,1)$ we have the following correspondence
    \[
    \begin{array}{cc|ccc|c}
        x_{1,1} & x_{1,2} & x_{2,1} & x_{2,2} & x_{2,3} & x_{3,1} \\
        \hline
        x_1 & x_2 & x_3 & x_4 & x_5 & x_6 \\ 
    \end{array}
    \]
    The map $\iota_{(2,3,1)}$ acts as follows
    \[  e_{1,0,1}\ e_{2,3,1} \mapsto  \Tr(x_{1,1}x_{2,0}x_{3,1})\Tr(x_{1,2}x_{2,3}x_{3,1}) = \Tr(x_1x_6)\Tr(x_2x_5x_6).  \]
    Note that $e_{0,\ldots,0}$ always maps to $\Tr(1)$.
\end{Example}

We can now describe the kernel of the map $\chi_{k}$, and therefore give a precise correspondence between identities and secant varieties. Recall that $M=m_1+\cdots+m_n$ and that we identified $F[\mathbb A^{M+1}]^{\otimes k}$ with $B_{k,M}$, under the identification
$u_{i,s}^{(j)}=u_{m'_i+s}^{(j)}$. Taking into account that we are working with the dual spaces,  Proposition \ref{prop:bridge} gives a map
\[ \varphi_{\overline m,k} \colon F[T_{\overline m}^*] \longrightarrow B_{k,M}. \]

\begin{Proposition}\label{prop:correspondence}
For every $\overline m=(m_1,\dots,m_n)$, $k\geq1$, the diagram 
\[\begin{tikzcd}
F[T_{\overline m}^*] \arrow[r, hook, "\iota_{\overline m}"] \arrow[d, "\varphi_{\overline m,k}"']
& F[X,\Tr]^{\ptr} \arrow[d, "\chi_{k}"] \\
B_{k,M} \arrow[r,hook] & B_{k}
\end{tikzcd}\]
is commutative. Consequently,
\begin{equation}\label{eq:main-chain}
 \iota_{\overline m} (I(\sigma_k(Y_{\overline m})))
 =\ker \chi_{k}\cap\Img(\iota_{\overline m}).
\end{equation}
\end{Proposition}

\begin{proof}
Let us start by showing that $\chi_{k}\circ\iota_{\overline m}=\varphi_{\overline m,k}$. Indeed, for every generator $e_{i_1,\ldots,i_n}$ of $F[T^\ast_{\overline m}]$, 
\begin{equation*}
\begin{split}
 \chi_{k}(\iota_{\overline m}(e_{i_1,\ldots,i_n})) &=
 \chi_{k}(\Tr(x_{1,i_1} \cdots x_{n,i_n})) \\
 &=\sum_{j=1}^k \alpha_j u_{1,i_1}^{(j)}\cdots u_{n,i_n}^{(j)} \\
 &=\varphi_{\overline m,k}(e_{i_1,\dots,i_n}).    
\end{split}    
\end{equation*}
Notice that the last equality follows by Proposition \ref{prop:bridge}. 

Now, since $\iota_{\overline m}$ is injective,
\begin{align*}
 \ker \chi_{k}\cap \Img(\iota_{\overline m})
 &=\{\iota_{\overline m}(g)\mid g\in F[T_{\overline m}^*],\ \chi_{k}(\iota_{\overline m}(g))=0\}\\
 &=\{\iota_{\overline m}(g)\mid g\in F[T_{\overline m}^*],\ \varphi_{\overline m, k}(g)=0\}\\
 &=\iota_{\overline m}(\ker \varphi_{\overline m,k})\\
 &=\iota_{\overline m} \left(I\left(\sigma_k(Y_{\overline m}) \right)\right),
\end{align*}
where the last equality is again by Proposition~\ref{prop:bridge}.
This proves \eqref{eq:main-chain}.
\end{proof}

Now we are in a position to prove the desired embedding.

\begin{Theorem}\label{thm: embedding}
    For every $\overline m=(m_1,\dots,m_n)$, $k\geq1$, the map $\iota_{\overline m}$ induces an embedding of $F[\sigma_k(Y_{\overline m})]$ in the relatively free algebra of the absolute trace identities of $D_k$ such that the following diagram is commutative:
    \[\begin{tikzcd}
    F[T_{\overline m}^*] \arrow[r, hook, "\iota_{\overline m}"] \arrow[d]
    & F[X,\Tr]^{\ptr} \arrow[d] \\
    F[\sigma_k(Y_{\overline m})] \arrow[r,hook] & \dfrac{F\langle X,\operatorname{Tr}\rangle^{\mathrm{ptr}}}{\operatorname{Id}_{\mathrm{abs}}^{\mathrm{ptr}}(D_k)}.
    \end{tikzcd}\]
\end{Theorem}
\begin{proof}
By Equation \eqref{eq:main-chain} and Lemma \ref{lem:kernel-En}, 
\[\iota_{\overline m} (I(\sigma_k(Y_{\overline m}))) \subseteq \operatorname{Id}^{\mathrm{tr}}_{\mathrm{abs},\mathcal C}(D_k).
\]
Thus, $\iota_{\overline m}$ induces an algebra homomorphism
\[ F[\sigma_k(Y_{\overline m})] \longrightarrow \displaystyle\frac{F[X,\operatorname{Tr}]^{\mathrm{ptr}}}
{\operatorname{Id}_{\mathrm{abs}, \mathcal{C}}^{\mathrm{ptr}}(D_k)} 
\cong \displaystyle\frac{F\langle X,\operatorname{Tr}\rangle^{\mathrm{ptr}}}
{\operatorname{Id}_{\mathrm{abs}}^{\mathrm{ptr}}(D_k)}. \]
We are left to show that this map is injective. To this end, take $f\in F[T_{\overline m}^*]$ such that $\iota_{\overline m}(f) \in \operatorname{Id}_{\mathrm{abs}, \mathcal{C}}^{\mathrm{ptr}}(D_k)$. We need to prove that $f\in I(\sigma_k(Y_{\overline m}))$. By Lemma \ref{lem:kernel-En}, $\iota_{\overline m}(f)\in \ker \chi_k$, hence the claim follows by Equation \eqref{eq:main-chain} and by the injectivity of the map $\iota_{\overline m}$.

\end{proof}

We now specialize to the case $\overline m =(1,\dots,1)$, that is $\dim U_i=2$ for every $i=1,\dots,n$. 
Setting
$$
T_n \coloneqq T_{(1,\dots,1)} = U_1 \otimes \cdots \otimes U_n,
$$
we define, for every subset $S \subseteq \{1,\ldots,n\}$,
$$
e_S = e_{1,\varepsilon_1}\otimes \cdots \otimes e_{n,\varepsilon_n} \:\:\mbox{with} \:\: \varepsilon_i = \left\{
\begin{array}{cl}
     1&  \mbox{if} \:\: i \in S, \\
     0&  \mbox{if} \:\: i \not\in S.
\end{array}
\right.
$$
Notice that, varying $S$, the vectors $e_S$ form a basis of $T_n$.

Accordingly we set 
$$\iota_n:=\iota_{(1,\dots,1)} \colon F[T_{n}^*]  \rightarrow F[X,\Tr]^{\ptr}.$$
Note that in this setting we have $x_{i,1}=x_i$ for any $i=1,\dots,n$, therefore $\iota_n(e_S)=p_S$ according to the notations of Section \ref{sec: free commutative}.

We get the following pivotal result.

\begin{Proposition}\label{prop: ideal and iota}
		Any pure trace $T$-ideal $I\subseteq F[ X,\Tr]^{\ptr}$ is generated by its polynomials lying in the images of the maps $\iota_n$, for $n\geq 1$, that is
		\[  I = \left\langle \bigcup_{n=1}^\infty \Img(\iota_n)\cap I \right\rangle_{T^{\ptr}}. \]
	\end{Proposition}
	\begin{proof}
		As recalled in Proposition \ref{rem: multilinear}, each pure $T^{\ptr}$-ideal $I\subseteq F[ X,\Tr]^{\ptr}$ is generated by the multilinear polynomials it contains, namely by the sets 
		\[ \{\PTl_n\cap I\}_{n\geq 0} .\]
        Note that $\PTl_0 \subseteq \Img(\iota_n)$ for every $n$, since $\Tr(1)=p_\emptyset\in \Img (\iota_n)$.
        Now, for any fixed $n\geq 1$, $p_S\in \Img (\iota_n)$ for any $S\subseteq \{1,\dots,n\}$. Therefore, $p_\pi\in \Img (\iota_n)$ for any $\pi\in\Part(n)$. By Lemma \ref{lemma: basis commutative ptn}, we conclude that $\PTl_n\subseteq \Img (\iota_n)$ and the claim follows.
	\end{proof}

Combining Proposition~\ref{prop:correspondence} with
Proposition~\ref{prop: ideal and iota} gives an exact description of the whole commutative absolute pure trace $T$-ideal in terms of secant ideals:

\begin{Corollary}\label{cor:whole-Tideal}
If $I\bigl(\sigma_k(Y_n)\bigr)$ is generated as an ideal by the polynomials $f_1,\dots,f_{s_n}\in F[T_{n}^*]$, then $\Id^{\ptr}_{\abs,\cC}(D_k)$ is generated as a $T^{\ptr}$-ideal by the set
\[ \bigcup_{n\geq1} \{ \iota_n(f_1),\dots,\iota_n(f_{s_n})\}. \]

\end{Corollary}

\begin{proof}
Apply Proposition~\ref{prop: ideal and iota} to
$I=\Id^{\ptr}_{\abs,\mathcal{C}}(D_k)$ and replace each intersection
$I\cap\Img(\iota_n)$ using \eqref{eq:main-chain} and Lemma \ref{lem:kernel-En}.

Hence, for every $k\geq1$,
\begin{equation}\label{eq:whole-Tideal}
 \Id^{\ptr}_{\abs,\cC}(D_k)
 =\left\langle
   \bigcup_{n\geq1}
   \iota_n\!\left(I\bigl(\sigma_k(Y_n)\bigr)\right)
   \right\rangle_{T^{\ptr}},
\end{equation}
which ends the proof.
\end{proof}

\section{\bf Application to the Berele--Catoiu question} \label{sec: Berele-Catoiu}

In this section, we apply the machinery developed in the previous sections to the Berele--Catoiu question (see \cite[Question 5]{BereleCatoiu}), proving that its answer is affirmative for $D_1$ and $D_2$.

\subsection{\textbf{The case of $D_1$}} We aim to answer affirmatively to Question \ref{Question} for $k=1$, i.e., we shall prove the following result for the algebra $D_1 = F$. 

\begin{Theorem}\label{thm: absolute pure id of F}
The trace $T$-ideal of absolute pure trace identities is 
\[
\Id_{\mathrm{abs}}^{\ptr}(F)= \langle \Tr([x_1,x_2]x_3),\ \Delta_2 \rangle.
\]
\end{Theorem}

We address this by dealing with the corresponding mixed version, that is, Question \ref{Question mixed}. This result could be proven using the machinery developed in the previous section and the techniques presented in the following one (see Theorem \ref{th:D2_generators}). Nevertheless, we here provide a classical proof, which only involves PI-theory tools.

Recall that 
\[ 
\Delta_2' = \Tr(x_1x_3)x_2 - \Tr(x_2x_3)x_1. 
\]

\begin{Theorem}\label{thm: absolute id of F}
The trace $T$-ideal of absolute mixed trace identities is 
\[
\Id_\mathrm{abs}^{\tr}(F)= \langle [x_1,x_2],\ \Delta_2' \rangle.
\]
\end{Theorem}

\begin{proof}
Clearly, $I \coloneqq  \langle [x_1,x_2],\ \Delta_2' \rangle \subseteq \Id_{\mathrm{abs}}^{\tr}(F)$. Moreover, setting $x_2=x_3=1$ in $\Delta_2'$ we get the following consequence of the identity $\Delta_2'\equiv 0$: 
\begin{equation}\label{eq:D1identity}
    \Tr(x_1)- \Tr(1) x_1 \equiv 0.
\end{equation}

In order to prove the opposite inclusion, let
\[
f(x_1,\dots,x_n)\in \MT_n \cap \Id_{\mathrm{abs}}^{\tr}(F).
\]

As a consequence of Equation \eqref{eq:D1identity}, for a finite number of suitable scalars $\lambda_i\in F$, we may write
\[
f \equiv \sum_{i = 0}^d \lambda_i\Tr(1)^i x_1\cdots x_n \mod I,
\]
where $d$ is the trace degree of $f$.

Now evaluate this polynomial on the algebra $F$ endowed with the trace $\tr_\alpha(a)=\alpha a\in F[\alpha]$, according to the substitution
\[
x_1=x_2=\cdots=x_n=1.
\]
Since $f\in \Id^{\tr_\alpha}(F)$, by Proposition \ref{prop:abs=generic}, we get
\[
0=f(1,\dots,1)=\lambda_0+\lambda_1\alpha+\cdots+\lambda_d\alpha^d.
\]
Hence it must be the zero polynomial. Therefore
\[
\lambda_0=\lambda_1=\cdots=\lambda_d=0
\]
and $f\equiv 0\pmod I$, i.e., $f\in I$. 
\end{proof}

\begin{Remark}
We emphasize that the proof of the previous theorem hinges on the fact that we included $\Tr(1)$ in the free trace algebra $F\langle X,\Tr \rangle$. If this was not the case, the substitution $x_i\mapsto 1$ would not be an endomorphism $F\langle X,\Tr\rangle^{\tr}$ and the $T^{\tr}$-ideal generated by $\Delta'_2$ could not contain the polynomials 
\[  \Delta'_2|_{x_2=1} = \Tr(x_1x_3)-\Tr(x_3)x_1\ \text{ and }\
\Delta'_2|_{x_3=1} = \Tr(x_1) x_2 - \Tr(x_2) x_1, \]
since they are of lower polynomial degree than $\Delta'_2$.
\end{Remark}

\subsection{\textbf{The case of $D_2$}}
Here we provide an explicit description of the $T$-ideal of absolute trace identities of diagonal matrices of size two. The proof combines the correspondence established in Section \ref{sec: T-ideals and secant ideals} with Raicu’s theorem on the defining ideal of the first secant variety of a Segre variety (Theorem \ref{thm: Raicu}).

\begin{Theorem}\label{th:D2_generators}
    Every absolute pure trace identity of $D_2$ follows from commutativity inside trace factors and
the determinantal identity $\Delta_3$, that is
\[
\operatorname{Id}^{\mathrm{ptr}}_{\mathrm{abs}}(D_2)
 = \big\langle \operatorname{Tr}([x_1,x_2]x_3),\,\Delta_3\big\rangle_T.
\]
   Furthermore, the $T$-ideal of absolute mixed trace identities of $D_2$ is
\[
\operatorname{Id}^{\mathrm{tr}}_{\mathrm{abs}}(D_2)
    =\bigl\langle[x_1,x_2],\ \Delta_3'\bigr\rangle_{T}.
\]
\end{Theorem}
\begin{proof}
Recalling that, as done in Section \ref{sec: free commutative}, it is easier to work modulo the ideal $\mathcal{C}$ generated by the commutator,
it suffices to prove that \[
\operatorname{Id}^{\mathrm{ptr}}_{\mathrm{abs},\mathcal C}(D_2)=\langle \overline{\Delta_3}\rangle_T,
\]
where $\overline{\Delta_{3}}$ denotes the image of $\Delta_{3}$ under the natural projection $F\langle X,\Tr\rangle \to F[ X,\Tr]$. 

An inclusion has already been discussed in Lemma \ref{lemma: determinal identity}. 

Now, let us then attack the opposite. 
By Corollary \ref{cor:whole-Tideal}, $\operatorname{Id}^{\mathrm{ptr}}_{\mathrm{abs},C}(D_2)$ can be recovered by applying $\iota_n$ to the generators of the ideal of the first secant variety of $Y_n$.
By Theorem \ref{thm: Raicu}, each $I\bigl(\sigma_2(Y_n)\bigr)$ is generated, as an ideal, by the $3 \times 3$ minors of the generic matrix $\mathcal{F}_{I,J}$ given by the $(I,J)$-flattening, for each partition $I\cup J=\{1,\dots,n\}$. 

According to our notations, these flattening matrices are given by \begin{equation}\label{eq: flattenings}
\mathcal{F}_{I,J}=(e_{S\cup R})_{S\subseteq I,\,R\subseteq J},
\end{equation}
for $\{1,\ldots,n\}=I\cup J$, $I\cap J=\emptyset$.

Now consider a $3\times 3$ minor of (\ref{eq: flattenings})
\[
\det\bigl(e_{S_i\cup R_j}\bigr)_{1\leq i,j\leq3},
\quad S_1,S_2,S_3\subseteq I,\quad R_1,R_2,R_3\subseteq J,
\]
where the chosen row and column subsets are pairwise distinct. 

By applying $\iota_n$ to each entry of the flattenings, we get 
\[
\iota_n(e_{S_i\cup R_j})
=p_{S_i\cup R_j}=\operatorname{Tr}(u_i v_j),
\]
where \[
u_i \coloneqq \prod_{s\in S_i}x_s,\qquad
v_j \coloneqq \prod_{t\in R_j}x_t\qquad 1\leq i,j\leq3,
\]
interpreting an empty product as $1$. 
Consequently,
\begin{align*}
\iota_n(\det\bigl(e_{S_i\cup R_j}\bigr)_{1\leq i,j\leq3})
 &=\det\bigl(\operatorname{Tr}(u_i v_j)_{1\leq i,j\leq3} \bigr) = \overline\Delta_3(u_1,u_2,u_3,v_1,v_2,v_3),
\end{align*}
which  is clearly a consequence of $\overline\Delta_3$.

The last statement follows directly from the discussion at the end of Section \ref{sec: Dk and absolute}.
\end{proof}

\section{\textbf{Absolute trace codimensions and applications}} \label{sec: codimensions}

In this section, we turn our attention to the study of the codimension sequence of $D_k$. Although we do not have an explicit basis for the spaces of multilinear pure trace polynomials modulo the absolute trace identities of $D_2$, we show that Raicu's result, which played a crucial role in determining the corresponding absolute pure trace $T$-ideal, also allows us to compute their dimensions.
Indeed, the decomposition in Theorem \ref{thm: Raicu} determines both the Hilbert function of
$\sigma_2(Y_{\overline m})$ and the codimensions of the absolute trace identities, since both
are obtained from the same multiplicities $\nu_{\lambda,r}$, weighted differently, as we will soon show.

\smallskip

Let $\MTl_{n,r}$ (resp., $\PTl_{n,r}$) be the space of multilinear (resp., pure) polynomials of polynomial degree $n$ and trace degree $r$.
Define 
\[ 
\MTl_{n,r}(D_k) := \frac{\MTl_{n,r}}{\MTl_{n,r} \cap \Id_{\mathrm{abs},\mathcal C}^{\tr}(D_k)},\quad  \PTl_{n,r}(D_k) := \frac{\PTl_{n,r}}{\PTl_{n,r} \cap \Id_{\mathrm{abs},\mathcal C}^{\ptr}(D_k)}. 
\]
The \emph{absolute trace mixed (resp., pure) codimensions} of polynomial degree $n$ and trace degree $r$ of $D_k$ are denoted by
\[ 
c_{n,r}^{\mathrm{\tr, abs}}(D_k) := \dim \MTl_{n,r}(D_k),\quad  c_{n,r}^{\ptr, \mathrm{abs}}(D_k) := \dim \PTl_{n,r}(D_k). 
\]

Before moving on to the calculation of these objects, let us underline their importance. 
By Proposition \ref{rem: multilinear}, the pure absolute
trace identities of $D_k$ are generated by their
multilinear components.

It is easy to see that there are no non-zero absolute trace identities
in $\PTl_0=F[\Tr(1)]$. Indeed, if
$f\in F[\Tr(1)]$ is an absolute trace identity, then
\[
f(\alpha_1+\cdots+\alpha_k)=0
\]
for every $\alpha_1,\ldots,\alpha_k\in F^\times$.
Since $F$ is infinite, this implies $f=0$.
Therefore, it is sufficient to consider
multilinear pure trace identities
$f\in\PTl_n$, for $n\geq1$.
We now show that we can further restrict
our attention to the spaces $\PTl_{n,r}$.

\begin{Proposition}
    The $T^{\ptr}$-ideal of the pure absolute trace identities of $D_k$ is generated by its intersection with the spaces
\[
\PTl_{n,r},
\qquad n,r\geq1.
\]
\end{Proposition}
\begin{proof}
Let $f\in\PTl_n$ be an absolute trace identity
and write
\[
f=\sum_{r\geq1}f_r,
\qquad
f_r\in\PTl_{n,r}.
\]

Fix arbitrary elements $a_1,\ldots,a_n\in D_k$
and non-zero scalars
$\alpha_1,\ldots,\alpha_k\in F^\times$.
Since $f$ is an absolute trace identity, for every
$c\in F^\times$ we have
\[
f(a_1,\ldots,a_n;
t_{c\alpha_1,\ldots,c\alpha_k})=0.
\]
Since each $f_r$ has trace degree $r$,
this equality becomes
\[
\sum_{r\geq1}
c^r
f_r(a_1,\ldots,a_n;
t_{\alpha_1,\ldots,\alpha_k})=0.
\]
As $F$ is infinite, all the coefficients
of this polynomial in $c$ must vanish.
Hence
\[
f_r(a_1,\ldots,a_n;
t_{\alpha_1,\ldots,\alpha_k})=0
\]
for every $r\geq1$. Since the evaluation and the non-zero trace
coefficients were arbitrary, each $f_r$
is itself an absolute trace identity. The claim follows. 
\end{proof}

 Next, we examine the relationship between the absolute mixed and pure trace codimensions and compare them with the corresponding codimensions for a fixed trace.

Multiplication by $\operatorname{Tr}(1)$ induces a linear map $\mu_{n,r}$ defined, for every monomial $m$, as 
\[
\begin{aligned}
\mu_{n,r} \colon\PTl_{n,r}(D_k)
&\longrightarrow
\PTl_{n,r+1}(D_k),\\
m &\longmapsto \operatorname{Tr}(1)m.
\end{aligned}
\]
Since $\operatorname{Tr}(1)$ is non-zero for the generic trace,
the map is injective and
\[
c_{n,r}^{\mathrm{ptr},\mathrm{abs}}(D_k)
\leq
c_{n,r+1}^{\mathrm{ptr},\mathrm{abs}}(D_k).
\]

Suppose now that $r\geq n$. Every pure trace monomial of polynomial
degree $n$ and trace degree $r+1$ has the form
$\operatorname{Tr}(1)^\ell p_\pi$, where $p_\pi$ contains
$|\pi|$ trace factors of positive polynomial degree. Thus
\[
\ell+|\pi|=r+1,\qquad
|\pi|\leq n \]
which implies
\[
\ell=r+1-|\pi|\geq r+1-n\geq 1.
\]
It follows that
\[
\operatorname{Tr}(1)^\ell p_\pi
=
\operatorname{Tr}(1)
\bigl(\operatorname{Tr}(1)^{\ell-1}p_\pi\bigr),
\]
where the factor in parentheses has trace degree $r$.
Consequently, $\mu_{n,r}$ is surjective for $r\geq n$, and
\[
c_{n,r}^{\mathrm{ptr},\mathrm{abs}}(D_k)
=
c_{n,r+1}^{\mathrm{ptr},\mathrm{abs}}(D_k),
\quad \text{ for all }\ r\geq n,
\]
namely, for a fixed $n$, the sequence $\{c_{n,r}^{\mathrm{ptr},\mathrm{abs}}(D_k)\}_{r\geq 0}$ is \emph{eventually constant}. 

By what has been seen at the end of Section \ref{sec: PI}, the map
\[
\begin{aligned}
\Phi_{n,r}\colon
\MTl_{n,r}(D_k)
&\longrightarrow
\PTl_{n+1,r+1}(D_k),\\
f &\longmapsto \operatorname{Tr}(f x_{n+1})
\end{aligned}
\] 
is surjective. On the other hand, it is also injective by non-degeneracy of the generic trace.  Therefore
$\Phi_{n,r}$ is an isomorphism, and
\begin{equation}\label{eq: pure and mixed codimensions}
c_{n,r}^{\mathrm{tr},\mathrm{abs}}(D_k)
=
c_{n+1,r+1}^{\mathrm{ptr},\mathrm{abs}}(D_k).
\end{equation}
For this reason, in the calculations of the absolute trace codimensions it is enough to focus on either the mixed ones or the pure ones.

Let us first calculate the absolute trace codimensions for $k=1$. From the proof of Theorem \ref{thm: absolute id of F}, we can easily deduce that, 
for any $r\geq 0,$ the polynomial $\Tr(1)^r x_1\cdots x_n$ forms a basis of $\MTl_{n,r}(F)$. As a consequence,
\[
c_{n,r}^{\tr, \mathrm{abs}}(F) = c_{n,r}^{\ptr, \mathrm{abs}}(F) = 1,
\]
for any $n,r\geq 1$.

Let us now move on to the case $k=2$. 
Raicu's theorem allows to compute the quantities $c_{n,r}^{\ptr, \mathrm{abs}}(D_2)$ for any $n,r\geq 1$ from the decomposition of $F[\sigma_2(Y_n)]$ in irreducible modules. In order to do it we need to identify the preimage of $\PTl_{n,r}$ under the map $\iota_n \colon F[T_n] \to F[X, \Tr]^{\ptr}$.
Recall that in our case $T_n=U_1\otimes \cdots\otimes U_n$ is a tensor product of 2-dimensional spaces, so the decomposition of Theorem \ref{thm: Raicu} is done with respect to the group $\GL_2(F)^n$.

The first observation is that the degree of a polynomial $f\in F[T_n^*]$ corresponds to the trace degree of $\iota_n(f)\in F[X, \Tr]^{\ptr}$. Indeed, the image of a single variable $e_S$ is a monomial of trace degree 1, thus the product of $r$ variables of $F[T_n^*]$ has image with homogeneous trace degree $r$ in $F[X, \Tr]^{\ptr}$. 

The next step is to determine which polynomials of $F[T_n^*]$ correspond to multilinear polynomials through $\iota_n$.

For any $\underline{\xi} =(\xi_1,\dots,\xi_n)\in (F^\times)^n$ set
\[ 
d_{\underline{\xi}} = 
\left(
\begin{pmatrix}
    1 & 0 \\ 0 & \xi_1
\end{pmatrix}, \ldots,
\begin{pmatrix}
    1 & 0 \\ 0 & \xi_n
\end{pmatrix}
\right) \in \GL_2(F)^n.
\]

The group $ \{ d_{\underline{\xi}}\mid \underline{\xi} \in (F^\times)^n\} \cong (F^\times)^n$ is a torus of the algebraic group $GL_2(F)^n$, hence it induces a decomposition in weight spaces of any polynomial representation $V$ of $GL_2(F)^n$. 
In this context, the weight subspace of $V$ relative to the weight $(a_1,\dots,a_n)\in \mathbb{N}^n$ is defined as 
\[ V_{(a_1,\dots,a_n)} = \{ v\in V \mid  d_{\underline{\xi}} * v = \xi_1^{a_1}\cdots \xi_n^{a_n}v\} \]
and we have
\[ V = \bigoplus_{a_1,\dots,a_n\in\mathbb{N}} V_{(a_1,\dots,a_n)}. \]

\begin{Lemma}\label{lem: multilinear}
    For any $f\in F[T_n^*]$ we have that $\iota_n(f)\in F[X, \Tr]^{\ptr}$ is multilinear of degree $n$ if and only if
    \[d_{\underline{\xi}} * f = \xi_1\cdots\xi_n f\]
    for any $\xi_1,\dots,\xi_n\in F^\times$.
\end{Lemma}
\begin{proof}
    The polynomial $\iota_n(f)$ is multilinear if and only if $f\in F[T_n^*]$ is a linear combination of monomials 
    \[e_\emptyset^\ell\ e_{S_1}\cdots e_{S_k}\]
    such that $\{S_1,\dots ,S_k\}$ is a partition of $\{1,\dots,n\}$. Hence the statement of the lemma is proved if we show that such monomials span the weight space $F[T_n^*]_{(1,\dots,1)}$ under the action of the group $\{ d_{\underline{\xi}}\mid \underline{\xi} \in (F^\times)^n\} \subseteq GL_2(F)^n$.
    
    Fix a subset $S\subseteq \{1,\dots,n\}$ and $\underline{\xi} =(\xi_1,\dots,\xi_n)\in (F^\times)^n$. The action of $d_{\underline{\xi}}$ on the basis elements of $T_n^*$ is given by
    \[ d_{\underline{\xi}} * e_S = 
    \left(\begin{pmatrix} 
        1 & 0 \\ 0 & \xi_1
    \end{pmatrix} * e_{1,\varepsilon_1} \right)  
    \otimes \cdots \otimes 
    \left(\begin{pmatrix} 
        1 & 0 \\ 0 & \xi_n
    \end{pmatrix} * e_{n,\varepsilon_n} \right)  
    = \left( \prod_{i\in S} \xi_i \right) e_S. \]
    Now, a generic monomial of $F[T_n^*]$ has the form $e_\emptyset^\ell e_{S_1}\cdots e_{S_k}$ for some subsets $S_1,\dots ,S_k\subseteq \{1,\dots,n\}$. Thus,
    \[ d_{\underline{\xi}} * e_\emptyset^\ell e_{S_1}\cdots e_{S_k} = \xi_1^{a_1}\cdots \xi_n^{a_n}\ e_\emptyset^\ell e_{S_1}\cdots e_{S_k}, \]
    where the exponent $a_i$ of $\xi_i$ corresponds to the number of times that the index $i$ appears in the subsets $S_1,\dots ,S_k$.
    Hence, the monomial $e_\emptyset^\ell e_{S_1}\cdots e_{S_k}$ is a weight vector of weight $(a_1,\dots,a_n)$. Moreover, $\{S_1,\dots ,S_k\}$ is a partition of $\{1,\dots,n\}$ if and only if $a_1=\dots=a_n=1$ and we are done.
\end{proof}

The previous lemma can be reformulated by saying that $\iota_n^{-1}(\PTl_{n})=F[T^*_n]_{(1,\dots,1)}$. Therefore,
\[ \iota_n^{-1}\left(\PTl_{n}(D_k)\right)=F[\sigma_k(Y_n)]_{(1,\dots,1)}. \]

Hence, to use the decomposition of Theorem \ref{thm: Raicu}, we need to determine the weight space of weight $(1,\dots,1)$ for any irreducible module of $\GL_2(F)^n$. Let us first recall an explicit description of the irreducible modules of $\GL_2(F)$, that is of the Shur modules $S_{(\lambda_1,\lambda_2)}U$, where $U$ is a two dimensional space. The polynomial algebra $F[x,y]$ is naturally a $\GL_2(F)$-module with the action
\[ 
a * f(x,y) = f( a_{11} x + a_{21} y, a_{12}x+a_{22}y),     
\]
for all $a = (a_{ij}) \in\GL_2(F)$ and $ f\in F[x,y]$.

For any $m\in\mathbb{N}$, the Schur modules $S_{(m)}U$ can be identified with the submodule of $F[x,y]$ given by all homogeneous polynomials of degree $m$. The Schur module $S_{(1,1)}U$ is isomorphic to the one-dimensional determinant representation given by the group homomorphism $\det \colon \GL_2(F)\to F^\times$. For any partition $\lambda=(\lambda_1,\lambda_2)$ of height at most two we have that
\[ S_{(\lambda_1,\lambda_2)}U \cong (S_{(1,1)}U)^{\otimes \lambda_2} \otimes S_{(\lambda_1-\lambda_2)}U \]
as $\GL_2(F)$-modules.

\begin{Lemma}\label{lem: irreducible_weight}
    Let $U_1,\dots,U_n$ be $2$-dimensional vector spaces.
For any $r\geq 1$ and any multipartition
$\lambda=(\lambda^1,\dots,\lambda^n)$, with
$\lambda^i\vdash r$ and each $\lambda^i$ of height
at most two, we have
    \[ \dim \left(S_{\lambda^1}U_1 \otimes \cdots \otimes S_{\lambda^n}U_n \right)_{(1,\dots,1)} = 
    \begin{cases}
        1 & \text{if } \lambda_2^i \leq 1 \text{ for all } i=1,\dots,n, \\
        0 & \text{otherwise.}
    \end{cases}  \]
\end{Lemma}
\begin{proof}
    For any $GL_2(F)$-module $V$ and any $\xi\in F^\times$, we set $\rho_\xi \colon V\to V$ as the map
    \[ \rho_\xi(v) = \begin{pmatrix}
    1 & 0 \\ 0 & \xi
    \end{pmatrix} * v, \]
    and we set
    \[ V_{(1)} = \{ v\in V \mid \rho_\xi(v)   = \xi v,\ \forall \xi\in F^\times \}. \]
    We clearly have
    \[ \left(S_{\lambda^1}U_1 \otimes \cdots \otimes S_{\lambda^n}U_n \right)_{(1,\dots,1)} \cong \left(S_{\lambda^1}U_1\right)_{(1)} \otimes \cdots \otimes \left(S_{\lambda^n}U_n \right)_{(1)}. \]
    Fix a partition $\lambda=(\lambda_1,\lambda_2)$ of height at most two.
    The set of monomials $\{x^iy^j\mid i+j= \lambda_1-\lambda_2 \}\subseteq F[x,y]$ spans $S_{(\lambda_1-\lambda_2)}U$. Moreover, it is a basis of eigenvectors of the map $\rho_\xi \colon S_{(\lambda_1-\lambda_2)}U\to S_{(\lambda_1-\lambda_2)}U$ for any $\xi \in F^\times$. Indeed,
    \[ \rho_\xi(x^iy^j) = \xi^j x^iy^j. \]
    Hence the eigenvalues of $\rho_\xi$ are $1,\xi,\dots,\xi^{\lambda_1-\lambda_2}$. Hence, by tensoring with $\lambda_2$ copies of the determinant representation, we get that the eigenvalues of $\rho_\xi \colon S_\lambda U\to S_\lambda U$ are $\xi^{\lambda_2}, \xi^{\lambda_2+1},\dots, \xi^{\lambda_1}$, each with multiplicity one. Therefore, $\left(S_{\lambda}U \right)_{(1)}$ is non-zero if and only if $\lambda_2\leq 1$ and, in this case, it has dimension one.
\end{proof}

We are now ready to give a formula relating the absolute codimensions of $D_2$ to the multiplicities of Raicu's theorem.

\begin{Proposition}\label{prop: codim_formula}
    For any $n,r\geq 1$ we have
    \begin{equation} \label{eq: c_nr 1}
     c_{n,r}^{\ptr,\mathrm{abs}}(D_2) = \sum_{\substack{\lambda=(\lambda^1,\ldots,\lambda^n) \\ \lambda^i \vdash r,\ \lambda^i_2\leq 1}} \nu_{\lambda,r}   
    \end{equation}

    where the multiplicities $\nu_{\lambda,r}$ are the ones appearing in Theorem \ref{thm: Raicu}.
\end{Proposition}
\begin{proof}
    It follows by Lemma \ref{lem: multilinear} that
    \[ \iota_n^{-1}\left(\overline{PT}_{n,r}(D_2)\right)=(F[\sigma_2(Y_n)]_r)_{(1,\dots,1)}. \]
    Therefore 
    \[ c_{n,r}^{\ptr,\mathrm{abs}}(D_2) = \dim  \overline{PT}_{n,r}(D_2) = \dim (F[\sigma_2(Y_n)]_r)_{(1,\dots,1)}. \]
    We get the result by applying Lemma \ref{lem: irreducible_weight} to the decomposition of $F[\sigma_2(Y_n)]_r$ given in Theorem \ref{thm: Raicu}.
\end{proof}

In the following result we obtain a self-contained expression for the absolute codimensions.

\begin{Theorem}\label{lem: codim_formula}
    For any $n,r\geq 1$ we have
    \begin{equation*} 
        c_{n,r}^{\ptr,\mathrm{abs}}(D_2) = 1 + \sum_{k=1}^n \binom{n}{k}\nu'_{k,r}
    \end{equation*}
    where the multiplicities $\nu'_{k,r}$ are given by:
    \begin{itemize}
    \item if $1\leq k \leq r$, then 
        \begin{equation}\label{eq: m'1}
            \nu'_{k,r} = 
            \left\{
            \begin{array}{ll}     
            \frac{k-1}{2} & \mbox{ if } k \mbox{ is odd},\vspace{2mm}\\
            \frac{k}{2} & \mbox{ if } k \mbox{ is even};
            \end{array}
            \right. 
        \end{equation}
    \item if $ k > r$, then 
        \begin{equation}\label{eq: m'2}
           \nu'_{k,r} = 
            \left\{
            \begin{array}{ll}     
            \frac{r}{2}  - 1 & \mbox{ if } k \mbox{ is odd and } r \mbox{ is even},\vspace{2mm}\\
            \frac{r}{2} & \mbox{ if } k \mbox{ is even and } r \mbox{ is even},\vspace{2mm}\\
            \frac{r-1}{2} & \mbox{ if } r \mbox{ is odd}.
            \end{array}
            \right. 
        \end{equation}
\end{itemize}
\end{Theorem}
\begin{proof}
    We wish to evaluate the summation \eqref{eq: c_nr 1} of Proposition \ref{prop: codim_formula} using the expression for $\nu_{\lambda,r}$ given in Equations \eqref{eq: mult1} and \eqref{eq: mult2}.
    Recall that for a multipartition $\lambda=(\lambda^1,\dots,\lambda^n)$ we set
    \[ f_\lambda = \max_{i=1,\ldots,n}\{\lambda_2^i\}\quad \mbox{ and }\quad e_\lambda = \sum_{i=1}^n \lambda_2^i. \] 
    Through the rest of the proof we assume that $\lambda^i_3=0$ since these are the only multipartition contributing to \eqref{eq: c_nr 1}, according to the remarks preceding Theorem \ref{thm: Raicu}.
    
    Fix an integer $r\geq 1$.
    The summation in \eqref{eq: c_nr 1} runs over the multipartitions $\lambda$ such that $\lambda^i\vdash r$ and $\lambda^i_2\leq 1$. So, for each such partition we have $f_\lambda\leq 1$. If $r\geq 2$, this means that $\lambda^i\in\{(r),(r-1,1)\}$ for each $i=1,\dots,n$. If $r=1$, we must have $\lambda^i=(1)$ for each $i\leq n$. In any case, there is only one multipartition with $f_\lambda=0$, namely the one with $\lambda^i=(r)$ for each $i\leq n$. Its multiplicity is $\nu_{\lambda, r}=1$ by Equations \eqref{eq: mult1} and \eqref{eq: mult2}. If $f_\lambda=1$, hence $r\geq 2$, then $e_\lambda$ corresponds to the number of partitions in $\lambda$ that are equal to $(r-1,1)$. Therefore, $e_\lambda\leq n$ and for any fixed $k\leq n$ there are exactly $\binom{n}{k}$ multipartitions $\lambda$ with $e_\lambda=k$ and they all have the same multiplicity. Setting $\nu'_{k,r}=\nu_{\lambda, r}$, where $\lambda$ is any multipartition with $f_\lambda=1$ and $e_\lambda=k$, we get the result after careful computation, studying all the subcases arising from the possible $\lambda$'s. 
\end{proof}

A direct computation allows us obtain an even more explicit expression for the absolute codimension, which does not rely on the multiplicities introduced before. In the following sums, we adopt the usual convention that a sum is zero whenever its lower index exceeds its upper index.

\begin{Corollary} \label{th:abs_codimensions}
    For any $n,r\geq 1$, the absolute pure codimensions of $D_2$ are given by
    \begin{equation}\label{eq: c_nr 2}
    c_{n,r}^{\ptr,\mathrm{abs}}(D_2) = 1 + \sum_{s=2}^r\sum_{\substack{k=s \\ k\equiv s \; \mathrm{mod} \;2}}^{n} \binom{n}{k}.
    \end{equation}
    In particular, if $r\geq n$ we have
    \[ c_{n,r}^{\ptr,\mathrm{abs}}(D_2) = (n-1) 2^{n-2} +1.\]
    Moreover, for any fixed $ r\geq 2$, we get
    \[ c_{n,r}^{\ptr,\mathrm{abs}}(D_2) = (r-1)2^{n-1} + O(n^{r-2}), \text{ as } n\to \infty .\]
\end{Corollary}
\begin{proof}
    For any $r\geq 1$, we consider the following telescoping sum:
    \[ c_{n,r}^{\ptr,\mathrm{abs}}(D_2) = c_{n,1}^{\ptr,\mathrm{abs}}(D_2) + \sum_{s=2}^r \left( c_{n,s}^{\ptr,\mathrm{abs}}(D_2) - c_{n,s-1}^{\ptr,\mathrm{abs}}(D_2) \right).  \]
    By Theorem \ref{lem: codim_formula}, we have $c_{n,1}^{\ptr,\mathrm{abs}}(D_2)=1$ and, for $s\geq 2$,
    \[ c_{n,s}^{\ptr,\mathrm{abs}}(D_2) - c_{n,s-1}^{\ptr,\mathrm{abs}}(D_2) = \sum_{k=1}^n \binom{n}{k} (\nu'_{k,s} - \nu'_{k,s-1}). \]
    By a case by case analysis of Equations \eqref{eq: m'1} and \eqref{eq: m'2}, we get that 
    \[ \nu'_{k,s} - \nu'_{k,s-1} = \begin{cases}
        1, & \text{if } k\geq s \text{ and } k\equiv s \; \mathrm{mod \; 2},\\
        0, & \text{otherwise}
    \end{cases} \]
    Hence,
    \[ c_{n,s}^{\ptr,\mathrm{abs}}(D_2) - c_{n,s-1}^{\ptr,\mathrm{abs}}(D_2) = \sum_{\substack{k=s \\ k\equiv s \; \mathrm{mod \; 2}}}^{n} \binom{n}{k}.  \]
 Equation \eqref{eq: c_nr 2} follows.

    To compute the value of $c_{n,r}^{\ptr,\mathrm{abs}}(D_2)$ for a fixed value of $r$ we will use the following well known identities: 
    \[ \sum_{\substack{k=0\\ k \text{ even}}}^m \binom{m}{k} = \sum_{\substack{k=1\\ k \text{ odd}}}^m \binom{m}{k} = 2^{m-1}\quad \mbox{ and }\quad \sum_{k=0}^m \binom{m}{k}k = m2^{m-1}. \]
    If $r\geq n$ it is convenient to use Equations \eqref{eq: c_nr 1} and \eqref{eq: m'1} to obtain
    \begin{align*}
        c_{n,r}^{\ptr,\mathrm{abs}}(D_2) &= 
        1 + \sum_{\substack{k=1\\ k \text{ odd}}}^n \binom{n}{k}\frac{k-1}{2} + \sum_{\substack{k=1\\ k \text{ even}}}^n \binom{n}{k}\frac{k}{2} \\
        &= 1 + \frac{1}{2}\left(  \sum_{k=1}^n \binom{n}{k}k - \sum_{\substack{k=1\\ k \text{ odd}}}^n \binom{n}{k} \right) \\
        &= 1+ \frac{1}{2} ( n2^{n-1} - 2^{n-1}) \\
        &= 1+ (n-1) 2^{n-2}.
    \end{align*}

    It is well known that $\binom{n}{k}$ is a polynomial in $n$ of degree $k$; hence, if $n$ is large enough, $\binom{n}{k}=O(n^k)$. This leads to the following asymptotic estimate
    \[ \sum_{\substack{k=s \\ k\equiv s\; \mathrm{mod} \;2}}^{n} \binom{n}{k} = \sum_{\substack{k=1 \\ k\equiv s\; \mathrm{mod} \;2}}^{n} \binom{n}{k} -\sum_{\substack{k=1 \\ k\equiv s\; \mathrm{mod} \;2}}^{s-2} \binom{n}{k} = 2^{n-1} + O(n^{s-2}),\]
    which, by \eqref{eq: c_nr 2}, implies that
    \[ c_{n,r}^{\ptr,\mathrm{abs}}(D_2) = \sum_{s=2}^r(2^{n-1} + O(n^{s-2})) = (r-1)2^{n-1} + O(n^{r-2}). \]
\end{proof}

Absolute codimension sequences can be conveniently packaged in their generating functions. In the ring of formal power series $F[[x,y]]$, define:
\begin{equation*}
\begin{split}
C^{\tr,\mathrm{abs}}(D_2; x,y) &=\sum_{n= 0}^\infty\sum_{r=0}^\infty c_{n,r}^{\tr,\mathrm{abs}}(D_2)x^ny^r, \\ 
C^{\ptr,\mathrm{abs}}(D_2; x,y) &=\sum_{n = 1}^\infty\sum_{r=1}^\infty c_{n,r}^{\ptr,\mathrm{abs}}(D_2)x^ny^r. 
\end{split}
\end{equation*}

By Equation \eqref{eq: pure and mixed codimensions}, we have
\[ C^{\ptr,\mathrm{abs}}(D_2; x,y) = xy C^{\tr,\mathrm{abs}}(D_2; x,y), \]
so it is enough to compute one generating function to obtain the other.

\begin{Theorem}
    The generating function for the absolute pure codimension sequence of $D_2$ is
    \[  
    C^{\ptr,\mathrm{abs}}(D_2; x,y) 
    = \frac{xy}{1-y}\left( \frac{1}{1-x} + \frac{xy}{(1-2x)(1-x-xy)}\right). 
    \]
\end{Theorem}
\begin{proof}
    Consider the series $(1-y)C^{\ptr,\mathrm{abs}}(D_2; x,y)$ and denote its coefficients by $a_{n,r}$, that is
    \[  
    (1-y)C^{\ptr,\mathrm{abs}}(D_2; x,y) = \sum_{n = 1}^\infty\sum_{r=0}^\infty a_{n,r}x^ny^r. 
    \]
    For any formal power series $\sum_{r=0}^\infty b_ry^r \in F[[y]] $, one has that
    \[
    (1-y) \sum_{r=0}^\infty b_r y^r = b_0 + \sum_{r=1}^\infty (b_r - b_{r-1})y^r.
    \]
    In our case, it follows that $a_{n,0}=0$, $a_{n,1}=1$ and, by Equation \eqref{eq: c_nr 2}, 
    \[ 
    a_{n,r}= 
    c_{n,r}^{\ptr,\abs}(D_2) - c_{n,r-1}^{\ptr,\abs}(D_2) 
    = \sum_{\substack{k=r \\ k\equiv r\; \mathrm{mod} \;2}}^{n} \binom{n}{k}, \quad\text{ for all } r\geq 2 . 
    \]
    Moreover, by standard computations in $F[[y]]$,
    \[ (1-y^2)\sum_{r=0}^\infty a_{n,r}y^r = a_{n,0} + a_{n,1}y + \sum_{r=2}^\infty (a_{n,r} - a_{n,r-2})y^r. \]
    We get that
    \begin{equation*}
    \begin{split}
        a_{n,2} - a_{n,0} &= 2^{n-1} - 1, \\
        a_{n,3} - a_{n,1} &= 2^{n-1} - n - 1, \\
        a_{n,r} - a_{n,r-2} &= -\binom{n}{r-2}, \quad\text{for all }\ r\geq 4,
    \end{split}
    \end{equation*}
    where we use the standard convention that $\binom{n}{k}=0$ whenever $k>n$.
    Therefore
    \begin{align*}
        (1-y^2)\sum_{r=0}^\infty a_{n,r}y^r &= y + (2^{n-1} - 1)y^2 + (2^{n-1} - n - 1)y^3 - \sum_{r=4}^\infty \binom{n}{r-2}y^r \\
        &= y + 2^{n-1} (y^2 + y^3) - y^3 - \sum_{r=2}^{n+2} \binom{n}{r-2}y^{r} \\
        &= y-y^3 + 2^{n-1}(y^2 + y^3) - y^2(1+y)^{n} \\
        &= y(1-y^2) + y^2(1+y)(2^{n-1} - (1+y)^{n-1}).
    \end{align*}
    Dividing by $(1-y^2)$, we get
    \[ \sum_{r=0}^\infty a_{n,r}y^r = y + \frac{y^2}{1-y}(2^{n-1} - (1+y)^{n-1}). \]
    Multiplying by $x^n$ and summing over $n\geq 1$, we obtain
    \begin{align*}
        (1-y)C^{\ptr,\mathrm{abs}}(D_2; x,y) &= y\sum_{n=1}^\infty x^n +  \frac{xy^2}{1-y}\left( \sum_{n=1}^\infty (2x)^{n-1} -  \sum_{n=1}^\infty ((1+y)x)^{n-1} \right) \\
        &= \frac{xy}{1-x} + \frac{xy^2}{1-y}\left( \frac{1}{1-2x} - \frac{1}{1-x-xy} \right) \\
        &= \frac{xy}{1-x} + \frac{x^2y^2}{(1-2x)(1-x-xy)}.
    \end{align*}
    And the theorem follows.    
\end{proof}

We conclude by showing some consequences of our computations.

Let $(A,t)$ be an algebra with trace and let $\mathrm{PT}_n(A,t)$
denote the space of multilinear pure trace polynomials modulo
the pure trace identities for $t$. Set $c_n^{\ptr}(A,t) \coloneqq \dim \mathrm{PT}_n(A,t)$. 

Now, assume that $\Id_{\abs}^{\ptr}(D_k) \subseteq \Id^{\ptr}(A,t)$. This is the case of $A=D_k$ with some fixed trace. In this situation, we get a surjection 
\[
\PTl_{n,r}(D_k)
\twoheadrightarrow
\PT_n(A,t),
\qquad \forall \; r\geq n.
\]

In particular,
\[
c_n^{\ptr}(A,t)
\leq c_{n,n}^{\mathrm{ptr},\mathrm{abs}}(D_k), \qquad\forall \; n\in \mathbb{N}.
\]

Moreover, if, for some $r\geq 1$, $A$ satisfies also an identity of the type
\begin{equation}\label{eq:trace_bound_identity}
     \Tr(x_1)\Tr(x_2)\cdots\Tr(x_r) + \text{ terms of lower trace degree},  
\end{equation}
then we have a surjection
\[
\PTl_{n,r}(D_k) \twoheadrightarrow \PT_n(A,t), \qquad \forall \; n\in \mathbb{N}
\]
and
\[ c_n^{\ptr}(A,t) \leq c_{n,r}^{\mathrm{ptr},\mathrm{abs}}(D_k), \qquad\forall n\in \mathbb{N}.\]

Therefore, as a consequence of Corollary \ref{th:abs_codimensions}, for any commutative trace algebra $(A,t)$ satisfying $\Delta_3$ we have that
\[ c_n^{\ptr}(A,t) \leq (n-1) 2^{n-2} +1.\]

If in addition, $A$ satisfies also an identity of the type \eqref{eq:trace_bound_identity}, then we get the stronger bound
\[ c_n^{\ptr}(A,t) \leq  (r-1)2^{n-1} + O(n^{r-2}), \text{ as } n\to \infty .\]

Note that the identities of the type \eqref{eq:trace_bound_identity} were studied by Berele in \cite{Berele2025}.

\section*{\bf Declaration on the use of Artificial Intelligence}

At an early stage of this research, S. Argenti, A. Ioppolo, E. Pascucci were working on the Berele--Catoiu question using a Young tableaux approach. During a ChatGPT Plus (OpenAI) session for a bibliographic search, the AI suggested a possible connection (without providing a precise mathematical
formulation) with Raicu's work \cite{Raicu2012}. Following this suggestion, A. Ioppolo contacted S. Marchesi, who subsequently joined the research project.

All mathematical statements and proofs presented in this work are the result of subsequent discussion among the authors without relying on any AI assistance.

\end{document}